\documentclass[11pt,reqno]{amsart}
\usepackage[T1]{fontenc}
\usepackage[utf8]{inputenc}
\usepackage{lmodern}
\usepackage{mathtools,amssymb}
\usepackage[a4paper,margin=29mm,headheight=14pt]{geometry}
\usepackage{microtype}
\usepackage{enumitem}
\usepackage[hidelinks]{hyperref}
\hypersetup{pdftitle={Observability of Dunkl-Schrodinger equations from sets with decaying thickness},pdfauthor={}}
\numberwithin{equation}{section}
\newtheorem{theorem}{Theorem}[section]
\newtheorem{proposition}[theorem]{Proposition}
\newtheorem{lemma}[theorem]{Lemma}
\newtheorem{corollary}[theorem]{Corollary}
\theoremstyle{definition}
\newtheorem{definition}[theorem]{Definition}
\theoremstyle{remark}
\newtheorem{remark}[theorem]{Remark}
\newcommand{\R}{\mathbb R}

\newcommand{\F}{\mathcal F_k}
\newcommand{\HH}{\mathcal H}
\newcommand{\OO}{\mathcal O}
\newcommand{\dd}{\,\mathrm d}
\newcommand{\one}{\mathbf 1}
\newcommand{\norm}[1]{\left\lVert #1\right\rVert}

\newcommand{\ip}[2]{\left\langle #1,#2\right\rangle}
\DeclareMathOperator{\Dom}{Dom}

\DeclareMathOperator{\supp}{supp}

\allowdisplaybreaks[1]
\setlist[enumerate]{label=\textup{(\roman*)},leftmargin=2.2em,itemsep=3pt}
\title[Observability for Dunkl--Schr\"odinger equations]{Observability of Dunkl--Schr\"odinger equations\newline from sets with decaying thickness}

\author[W. Qu]{Wei Qu}
\address{School of Mathematics and Statistics,
	Huazhong University of Science and Technology,
	Wuhan 430074, China}
\email{quwei@hust.edu.cn}

\author[X. Zhao]{Xingyu Zhao}
\address{School of Mathematics and Statistics,
	Huazhong University of Science and Technology,
	Wuhan 430074, China}
\email{zhaoxingyu@hust.edu.cn}
\thanks{Corresponding author: Xingyu Zhao.}

\author[Z. Duan]{Zhiwen Duan}
\address{School of Mathematics and Statistics,
	Huazhong University of Science and Technology,
	Wuhan 430074, China}
\email{duanzhw@hust.edu.cn}

\date{}

\begin{document}
\begin{abstract}
	We study the observability of fractional Dunkl--Schr\"odinger equations from sets with decaying thickness. We establish a quantitative uncertainty principle for the Dunkl transform at the complementary scales $\min(1,|x|^{-p})$ and $\min(1,|\xi|^{-1/p})$, where $p>0$. As an application, we prove that for fractional powers $s>1/2$ and sufficiently thick observation sets at a scale bounded above by $A\min(1,|x|^{-\alpha})$ for some $A>0$, observability holds for sufficiently large times when $\alpha=(2s-1)^{-1}$, and for every positive time when $\alpha>(2s-1)^{-1}$. We also derive two-time observability inequalities and exact controllability results.
\end{abstract}
\maketitle

\section{Introduction and main results}\label{sec:intro}

\subsection{Dunkl framework and observation sets}

Let $R\subset\R^d$ be a finite reduced root system with associated reflection group $G$, and let $k:R\to[0,\infty)$ be a $G$-invariant multiplicity function. Fix a positive subsystem $R_+$ of $R$ and normalize the roots so that $\langle \zeta,\zeta\rangle=2$ for all $\zeta\in R$. The Dunkl weight $w_k$, the associated measure $\mu_k$, and the homogeneous dimension $Q$ are given by
\begin{equation}\label{eq:measure}
	w_k(x)=\prod_{\zeta\in R_+}|\ip{x}{\zeta}|^{2k(\zeta)},\qquad
	\dd\mu_k(x)=w_k(x)\dd x,\qquad
	Q=d+2\sum_{\zeta\in R_+}k(\zeta).
\end{equation}
The Dunkl operators $T_j$, $j=1,\ldots,d$, and the associated Dunkl Laplacian $\Delta_k$ are defined by
\begin{equation}
	T_jf(x)=\partial_jf(x)+\sum_{\zeta\in R_+}k(\zeta)\zeta_j
	\frac{f(x)-f(\sigma_\zeta x)}{\ip{x}{\zeta}},
	\qquad \Delta_k=\sum_{j=1}^dT_j^2,
\end{equation}
where $\sigma_\zeta$ denotes the orthogonal reflection across the hyperplane $\zeta^\perp$. We work in the Hilbert space $L_k^2=L^2(\R^d,\mu_k)$ and denote by $\F$ the unitary Dunkl transform on $L_k^2$, which diagonalizes $-\Delta_k$ as multiplication by $|\xi|^2$.
We refer to \cite{deJeu,Dunkl,Dunkl5} for the basic theory and recall the relevant normalization conventions and kernel estimates in Section~\ref{sec:prelim}.

For $s>0$, we define the fractional Dunkl Laplacian
$A_s=(-\Delta_k)^s$ by
\begin{equation}\label{eq:As}
	A_s=\F^{-1}|\xi|^{2s}\F,\qquad
	\Dom(A_s)=\{f\in L_k^2:|\xi|^{2s}\F f\in L_k^2\}.
\end{equation}
Then $A_s$ is a nonnegative self-adjoint operator on $L_k^2$, with $A_1=-\Delta_k$.
We consider the fractional Dunkl--Schr\"odinger equation
\begin{equation}\label{eq:schrodinger}
	i\partial_t u-A_su=0,\qquad u(0)=u_0\in L_k^2,
\end{equation}
whose solution is understood in the unitary group sense:
\begin{equation}
	u(t)=e^{-itA_s}u_0.
\end{equation}
The case $s=1$ corresponds to the classical Dunkl--Schr\"odinger equation, while $k\equiv0$ reduces the equation to its Euclidean counterpart.

Given a measurable set $\OO\subset\R^d$ and $T>0$, we say that \eqref{eq:schrodinger} is \emph{observable from $\OO$ in time $T$} if there exists a constant $C_{\mathrm{obs}}(T)>0$ such that
\begin{equation}\label{eq:obs_definition}
	\norm{u_0}_{L_k^2}^2\leq C_{\mathrm{obs}}(T)
	\int_0^T\norm{e^{-itA_s}u_0}_{L_k^2(\OO)}^2\dd t,
	\qquad u_0\in L_k^2,
\end{equation}
where $\norm{v}_{L_k^2(\OO)}^2=\int_\OO|v(x)|^2\dd\mu_k(x)$.

For $p>0$, we introduce the continuous scale function
\begin{equation}\label{eq:rp}
	r_p(x)=\min\{1,|x|^{-p}\}\quad(x\neq0),
	\qquad r_p(0)=1.
\end{equation}

\begin{definition}\label{def:thick}
	Let $0<\gamma\leq1$, $0<\varepsilon<1$, and let 
	$\rho:\R^d\to(0,\infty)$ be a continuous function. 
	A measurable set $\OO\subset\R^d$ is said to be
	\emph{$(\gamma,\rho;\mu_k)$-thick} if
	\begin{equation}\label{eq:thickness}
		\mu_k(\OO\cap B(x,\rho(x)))\geq
		\gamma\mu_k(B(x,\rho(x)))\qquad(x\in\R^d).
	\end{equation}
	Similarly, a measurable set $S\subset\R^d$ is said to be
	\emph{$(\varepsilon,\rho;\mu_k)$-thin} if
	\begin{equation}\label{eq:thinness}
		\mu_k(S\cap B(x,\rho(x)))\leq
		\varepsilon\mu_k(B(x,\rho(x)))\qquad(x\in\R^d).
	\end{equation}
	In particular, $\OO$ is $(1-\varepsilon,\rho;\mu_k)$-thick
	if and only if its complement $\OO^c$ is
	$(\varepsilon,\rho;\mu_k)$-thin.
\end{definition}

When the scale function is constant, i.e., $\rho\equiv a>0$, condition~\eqref{eq:thickness} reduces to the usual weighted relative density condition. More precisely, a measurable set $\OO$ is said to be \emph{relatively dense with respect to $\mu_k$} if it is $(\gamma,a;\mu_k)$-thick for some $a>0$ and $0<\gamma\leq1$.

\subsection{Background, main results and contributions}
Observability concerns whether the full energy of a Schr\"odinger solution can be recovered from measurements on a spatial subset; on \(\mathbb R^d\), it is closely linked to uncertainty principles prohibiting simultaneous concentration in physical and frequency space. For observation sets described by local densities, the relevant Fourier results include the thin-set uncertainty principle of Shubin, Vakilian and Wolff~\cite{SVW} and its extension to complementary decaying scales by Kovrizhkin~\cite{KovDens}. These results complement the fixed-scale Logvinenko--Sereda theorem and its quantitative form~\cite{KovLS}.

Uncertainty principles enter Schr\"odinger theory in several distinct ways. Escauriaza, Kenig, Ponce and Vega~\cite{EKPV} used logarithmic convexity to derive Hardy-type uniqueness results from Gaussian decay at two times. Wang, Wang and Zhang~\cite{WWZ} related quantitative uncertainty inequalities to two-time observation for the free equation. Huang and Soffer~\cite{HS} combined an abstract Nazarov-type uncertainty principle with minimal-velocity estimates to obtain two-time observability for Schr\"odinger-type evolutions. For fractional equations, Martin and Pravda-Starov~\cite{MPS} used the Logvinenko--Sereda theorem and spectral criteria to study geometric conditions for exact controllability, including a characterization for one-dimensional fractional free equations. More directly related to the present work, Le Balc'h and Yu~\cite{LBY} established time-interval observability from sets that are thick at decaying spatial scales, using uncertainty principles adapted to those scales.

In Dunkl analysis, uncertainty principles were developed by R\"osler~\cite{Roesler1999}, Kawazoe and Mejjaoli~\cite{TKHM}, and Ghobber and Jaming~\cite{SGPJ}. Mukherjee~\cite{Mukherjee} proved unique continuation inequalities for evolutions generated by the Dunkl Laplacian and the Dunkl--Hermite operator, using dilations to overcome the lack of translation invariance of the weighted measure. Zhao, Xu and Duan~\cite{ZXD} established a thin-set uncertainty principle at the scale $r_1$ and applied it to two-time unique continuation. Zhao, Wei and Duan~\cite{ZWD} proved a Dunkl--Logvinenko--Sereda theorem and obtained observability for the Dunkl heat equation from weighted thick sets. These results provide, respectively, the thin-set starting point and the fixed-scale spectral input for the present paper.

Our aim is to establish quantitative observability estimates for fractional Dunkl--Schr\"odinger equations from sets with decaying thickness. The key analytic ingredient is an extension of the uncertainty principle for decaying densities from the scale pair $(r_1,r_1)$ to the complementary pair $(r_p,r_{1/p})$. Combining this uncertainty principle with spectral shell estimates, Miller's resolvent method~\cite{Miller}, and a Gaussian argument to control the low-energy spectral component, we obtain the following main results.

\begin{theorem}\label{thm:main}
Fix $s>1/2$, $\alpha\geq(2s-1)^{-1}$ and $A>0$. Suppose that $\rho$ is continuous, positive, and satisfies
\begin{equation}\label{eq:rho_bound}
 \rho(x)\leq A r_\alpha(x)\qquad(x\in\R^d).
\end{equation}
There exists $\gamma_*\in(0,1)$, depending only on $R,k,d,s,\alpha,A$, with the following properties for every measurable $(\gamma_*,\rho;\mu_k)$-thick set $\OO$.
\begin{enumerate}
\item If $\alpha=(2s-1)^{-1}$, there are $T_0,C>0$ such that
\begin{equation}\label{eq:critical_obs}
 \norm{u_0}_{L_k^2}^2\leq C\int_0^T
 \norm{e^{-itA_s}u_0}_{L_k^2(\OO)}^2\dd t
 \qquad(T\geq T_0).
\end{equation}
\item If $\alpha>(2s-1)^{-1}$, set
\begin{equation}\label{eq:cost_power}
 p_{s,\alpha}=\frac{1}{2s-1-1/\alpha}.
\end{equation}
There is $C>0$ such that
\begin{equation}\label{eq:main_obs}
 \norm{u_0}_{L_k^2}^2\leq
 C\exp(C T^{-p_{s,\alpha}})\int_0^T
 \norm{e^{-itA_s}u_0}_{L_k^2(\OO)}^2\dd t
 \qquad(T>0).
\end{equation}
\end{enumerate}
The constants $T_0,C$ can be chosen uniformly over all $\rho$ and $\OO$ satisfying the stated bounds. Both conclusions hold for every $u_0\in L_k^2$.
\end{theorem}

Every continuous positive $\rho$ with $\rho(x)=O(|x|^{-\alpha})$ satisfies \eqref{eq:rho_bound} for some $A$. Theorem~\ref{thm:main} therefore includes such scales without a radiality, monotonicity, or lower bound assumption on $\rho$. 

\begin{corollary}\label{cor:standard}
For $s=1$, sufficiently large relative density at a scale bounded by $A r_1$ implies observability for all sufficiently large times. At a scale bounded by $A r_\alpha$, with $\alpha>1$, it implies observability for every $T>0$, with
\begin{equation}\label{eq:ordinary_cost}
 C_{\mathrm{obs}}(T)\leq C\exp(C T^{-\alpha/(\alpha-1)}).
\end{equation}
In particular, if $\alpha\geq2$, the upper bound may be replaced by $C\exp(C/T^2)$.
\end{corollary}

The main harmonic analysis result of this paper is the following quantitative uncertainty principle at complementary scales, which generalizes the result in \cite{ZXD} from the scale pair $(r_1,r_1)$ to the complementary pair $(r_p,r_{1/p})$.

\begin{theorem}\label{thm:uncertainty}
For every $p>0$ there are $\varepsilon_p>0$ and $C_p>0$, depending only on $p,R,k,d$, such that, if $S$ is $(\varepsilon,r_p;\mu_k)$-thin and $\Sigma$ is $(\varepsilon,r_{1/p};\mu_k)$-thin with $0<\varepsilon\leq\varepsilon_p$, then
\begin{equation}\label{eq:uncertainty}
 \norm{f}_{L_k^2}^2\leq C_p\left(
 \norm{\one_{S^c}f}_{L_k^2}^2+
 \norm{\one_{\Sigma^c}\F f}_{L_k^2}^2\right)
 \quad(f\in L_k^2).
\end{equation}
More precisely, the operator norm of $\one_\Sigma\F\one_S$ is at most $C_p\sqrt\varepsilon$ before the smallness threshold is imposed.
\end{theorem}

This theorem also gives observation at two fixed times.
\begin{theorem}\label{thm:two_time}
Fix $p>0$, $A_1,A_2>0$ and $\tau>0$. Let $\rho_1,\rho_2$ be continuous positive functions such that $\rho_1\leq A_1 r_p$ and $\rho_2\leq A_2 r_{1/p}$. There are $\gamma_\tau\in(0,1)$ and $C_\tau>0$, depending only on these parameters and the root data, such that, whenever $\OO_j$ is $(\gamma_\tau,\rho_j;\mu_k)$-thick,
\begin{equation}\label{eq:two_time}
 \norm{u_0}_{L_k^2}^2\leq C_\tau\left(
 \norm{e^{iS\Delta_k}u_0}_{L_k^2(\OO_1)}^2+
 \norm{e^{i(S+\tau)\Delta_k}u_0}_{L_k^2(\OO_2)}^2\right)
\end{equation}
for every $S\in\R$ and $u_0\in L_k^2$.
\end{theorem}

\noindent\textbf{Contributions and scope.}
Compared with \cite{ZXD}, our main contribution in harmonic analysis is to establish the uncertainty principle at complementary scales in Theorem~\ref{thm:uncertainty} for every $p>0$, together with an explicit $O(\sqrt{\varepsilon})$ concentration bound. The proof reveals the role of the reciprocal exponent through a telescoping identity and relies on the positivity of radial Dunkl kernels in place of ordinary translation arguments.

On the observability side, we extend the fractional-order results of \cite{LBY} from the Euclidean setting to the weighted differential--difference framework of Dunkl analysis. Theorem~\ref{thm:main} distinguishes between the critical regime $\alpha=(2s-1)^{-1}$ and the supercritical regime $\alpha>(2s-1)^{-1}$. In the latter case, we obtain observability for every positive time with an explicit small-time exponent $p_{s,\alpha}$ and a density threshold independent of the observation time $T$.

\noindent\textbf{Proof strategy.}
The proof of Theorem~\ref{thm:uncertainty} builds on the dyadic decomposition and Schur estimate method of Shubin, Vakilian and Wolff~\cite{SVW}, its extension to complementary densities by Kovrizhkin~\cite{KovDens}, and the Dunkl thin-set argument of Zhao, Xu and Duan~\cite{ZXD}. The positivity of radial Dunkl translations and the relevant kernel estimates are based on the results of R\"osler~\cite{Rosler}, Thangavelu and Xu~\cite{TX}, and Dziuba\'nski and Hejna~\cite{DH,DH2}. The key step is to pair physical-space scales $2^j$ with frequency-space scales $2^{pj}$, which leads to a telescoping identity on the Dunkl transform side. The resulting Schur estimates yield the $O(\sqrt{\varepsilon})$ concentration bound at the complementary scales $(r_p,r_{1/p})$.

The proof of Theorem~\ref{thm:main} follows the approach of Le Balc'h and Yu~\cite{LBY}, which connects uncertainty principles for decaying densities with spectral shell estimates. Theorem~\ref{thm:uncertainty} controls the spectral component supported in a narrow shell, while the separation from the spectral parameter controls the complementary component. Miller's resolvent method~\cite{Miller}, based on a time cutoff and Plancherel's theorem, then yields large-time observability in the critical case and high-energy observability in the supercritical case. To control the low-energy spectral component, we combine the spectral inequality of Zhao, Wei and Duan~\cite{ZWD} with a Lebeau--Robbiano type spectral iteration, following the direct approach of Miller~\cite{MillerLR}, to establish a terminal-state observability inequality for the associated heat semigroup. The subsequent Gaussian filtering argument provides an abstract spectral realization of the Schr\"odinger-to-heat strategy employed by Su, Sun and Yuan~\cite{SSY} and Le Balc'h and Yu~\cite{LBY}. More precisely, we exploit the exact identity \eqref{eq:thm54-multiplier} and directly estimate the corresponding time tails. The choice of the spectral threshold $E\asymp T^{-2/\theta}$ then yields the small-time cost exponent $2a/\theta=p_{s,\alpha}$. Corollary~\ref{cor:standard} is obtained by specializing to $s=1$, while Corollary~\ref{cor:control} follows from the standard observability--controllability duality underlying~\cite{Miller}, formulated explicitly in terms of the reachability operator and its Gramian.

The proof of Theorem~\ref{thm:two_time} relies on the connection between uncertainty principles and two-time observability, as developed by Wang, Wang and Zhang~\cite{WWZ} and adapted to the Dunkl setting by Zhao, Xu and Duan~\cite{ZXD}. Using the explicit representation of the Dunkl--Schr\"odinger propagator from \cite{Mejjaoli,ZXD}, we reduce the two-time observability inequality to an uncertainty inequality via multiplication by a quadratic phase and a dilation. The homogeneity of $\mu_k$, together with the change-of-scale lemma, allows us to apply Theorem~\ref{thm:uncertainty} at the complementary scales.

\noindent\textbf{Organization of the paper.}
Section~\ref{sec:prelim} recalls the basic facts on weighted geometry, radial Dunkl kernel estimates, and the fixed-scale spectral inequality. Section~\ref{sec:uncertainty} is devoted to the proof of the uncertainty principle at complementary scales (Theorem~\ref{thm:uncertainty}). In Section~\ref{sec:timeinterval}, we establish Theorem~\ref{thm:main} and Corollary~\ref{cor:standard} by combining spectral shell estimates with the abstract observability argument, and derive the corresponding exact controllability result. Finally, Section~\ref{sec:twotime} establishes the two-time observability inequality in Theorem~\ref{thm:two_time}.

\section{Dunkl analysis and weighted geometry}\label{sec:prelim}

In this section, we present some basic facts about Dunkl analysis. Unless another norm is specified, $\norm{\cdot}_2$ denotes the norm of $L_k^2$. Constants may depend on the fixed root data $R,k,d$. Additional dependence is stated when needed. All geometric and operator inequalities are understood up to null sets when appropriate.

For $\zeta\in R$, write
\[
 \sigma_\zeta x=x-2\frac{\ip{x}{\zeta}}{|\zeta|^2}\zeta.
\]
The Dunkl operators on smooth functions are
\[
 T_jf(x)=\partial_j f(x)+\sum_{\zeta\in R_+}
 k(\zeta)\zeta_j\frac{f(x)-f(\sigma_\zeta x)}{\ip{x}{\zeta}},
 \quad 1\leq j\leq d.
\]
The apparent singularities in this formula are removable for smooth $f$. The Dunkl kernel $E_k(z,\xi)$ is characterized by
\[
 T_j^x E_k(x,\xi)=\xi_jE_k(x,\xi),\qquad E_k(0,\xi)=1.
\]
Let
\[
 c_k=\left(\int_{\R^d}e^{-|x|^2/2}\dd\mu_k(x)\right)^{-1}.
\]
We use
\begin{equation}\label{eq:transform}
 \F f(\xi)=c_k\int_{\R^d}f(x)E_k(x,-i\xi)\dd\mu_k(x).
\end{equation}
This transform is unitary on $L_k^2$, maps the Schwartz space onto itself, preserves radial functions, and satisfies $\F^2 f(x)=f(-x)$. On the Schwartz space,
\[
 \F(-\Delta_k f)(\xi)=|\xi|^2\F f(\xi),\qquad
 \Delta_k=\sum_{j=1}^dT_j^2.
\]
Definition~\eqref{eq:As} fixes the self-adjoint realization throughout the paper and avoids any implicit choice of domain in resolvent estimates. These transform facts can be found in \cite{deJeu,TX}.

The measure defined by \eqref{eq:measure} is $G$-invariant and homogeneous:
\begin{equation}\label{eq:homogeneity}
 \mu_k(aD)=a^Q\mu_k(D)\quad(a>0).
\end{equation}

The standard ball estimate (see \cite{DH2,DH}) is
\begin{equation}\label{eq:ballvolume}
 \mu_k(B(x,r))\asymp r^d
 \prod_{\zeta\in R_+}(|\ip{x}{\zeta}|+r)^{2k(\zeta)}.
\end{equation}
Root lengths are absorbed in the comparison constants. In particular,
\begin{equation}\label{eq:doubling}
 \mu_k(B(x,Lr))\leq C L^Q\mu_k(B(x,r))\quad(L\geq1),
 \qquad \mu_k(B(x,r))\geq c r^Q.
\end{equation}

We first compare local densities with respect to Lebesgue measure and the Dunkl measure; see also \cite{ZWD}.

\begin{lemma}\label{lem:lebesgue}
	There is $C>0$ such that, for every ball $D$ and every measurable $E\subset D$, we have
	\begin{equation}\label{eq:density_comparison}
		\frac{\mu_k(E)}{\mu_k(D)}\leq C\frac{|E|}{|D|},
	\end{equation}
	where $|\cdot|$ is the Lebesgue measure.
	Consequently, Lebesgue $(1-\varepsilon,\rho)$-thickness implies $(1-C\varepsilon,\rho;\mu_k)$-thickness whenever $1-C\varepsilon>0$.
\end{lemma}
\begin{proof}
	For $D=B(x,r)$ and $y\in D$, by the triangle inequality and the Cauchy--Schwarz inequality we have
	\begin{equation}
		\begin{split}
			|\langle y,\zeta\rangle|
			&=|\langle x+(y-x),\zeta\rangle|\\
			&\leq |\langle x,\zeta\rangle|
			+|\langle y-x,\zeta\rangle|\\
			&\leq |\langle x,\zeta\rangle|
			+|\zeta|r.
		\end{split}
	\end{equation}
	Since the root system is finite, the root lengths can be absorbed into a constant, i.e., there exists $C>0$ such that
	\begin{equation}
		|\langle y,\zeta\rangle|
		\leq C\big(|\langle x,\zeta\rangle|+r\big).
	\end{equation}
	By the definition of $w_k$ we have
	\begin{equation}
		w_k(y)
		\leq C\prod_{\zeta\in R_+}
		\big(|\langle x,\zeta\rangle|+r\big)^{2k(\zeta)}.
	\end{equation}
	Thus by \eqref{eq:ballvolume} we have
	\begin{equation}
		\sup_{y\in D}w_k(y)\leq
		C\prod_{\zeta\in R_+}(|\ip{x}{\zeta}|+r)^{2k(\zeta)}
		\leq C r^{-d}\mu_k(D).
	\end{equation}
	Hence,
	\begin{equation}
		\mu_k(E)\leq |E|\sup_{y\in D}w_k(y)\leq C|E|r^{-d}\mu_k(D),
	\end{equation}
	which proves \eqref{eq:density_comparison} since $|D|=\omega_dr^d$, where $\omega_d$ is the Lebesgue measure of the unit ball.
	
	Finally, if $\OO$ is Lebesgue
	$(1-\varepsilon,\rho)$-thick, then for every ball
	$D=B(x,\rho(x))$, we have
	\[
	|D\cap\OO^c|\leq\varepsilon|D|.
	\]
	Applying \eqref{eq:density_comparison} to
	$E=D\cap\OO^c$, we obtain
	\[
	\mu_k(D\cap\OO^c)
	\leq C\varepsilon\mu_k(D).
	\]
	Consequently,
	\begin{equation}
		\begin{split}
			\mu_k(D\cap\OO)
			&=\mu_k(D)-\mu_k(D\cap\OO^c)\\
			&\geq (1-C\varepsilon)\mu_k(D).
		\end{split}
	\end{equation}
	This proves the last assertion.
\end{proof}

The next lemma is used on the complement of the observation set. This choice preserves a density parameter that tends to one.

\begin{lemma}\label{lem:scale}
	Fix $p,A,c>0$. Suppose that $\rho$ is continuous, positive, and $\rho\leq A r_p$. If $S$ is $(\varepsilon,\rho;\mu_k)$-thin, then
	\begin{equation}\label{eq:thin_enlarged}
		\mu_k(S\cap B(x,t))\leq C_{p,A,c}\varepsilon\mu_k(B(x,t))
		\qquad\text{whenever }t\geq c r_p(x).
	\end{equation}
	In particular, $S$ is thin, with parameter $C\varepsilon$, at scales $r_p$ and $1$.
\end{lemma}
\begin{proof}
	We first show that $\rho(y)\leq C t$ for $y\in B(x,t)$. If $t\geq1$, this follows from $\rho\leq A\leq At$. If $t<1$ and $|x|\geq2$, since $|x-y|<t$, we have
	\begin{equation}
		|y|\geq|x|-|x-y|>|x|-t>|x|-1\geq \frac{|x|}{2}.
	\end{equation}
	Thus
	\begin{equation}
		\rho(y)\leq Ar_p(y)\leq A2^p r_p(x)\leq A2^p c^{-1}t.
	\end{equation}
	If $t<1$ and $|x|<2$, the lower bound $t\geq cr_p(x)\geq c2^{-p}$ yields
	\begin{equation}
		\rho(y)\leq Ar_p(y)\leq A\leq \frac{A2^pt}{c}.
	\end{equation}
	Combining the above three cases, we conclude that $\rho(y)\leq Ct$ for $y\in B(x,t)$, where $C$ depends only on $p,A,c$.
	
	Apply the Euclidean Besicovitch covering theorem to the family of balls $B(y,\rho(y))$ with centers $y\in B(x,t)$. It provides a finite or countable subfamily $\{D_j\}$ covering $B(x,t)$, up to an immaterial boundary, with overlap bounded by a constant $N_d$. The radii of these balls are bounded above as just shown, and the positive continuity of $\rho$ supplies a lower bound on compact sets. All selected balls lie in $B(x,(1+C)t)$. Therefore
	\begin{equation}
		\mu_k(S\cap B(x,t))
		\leq\sum_j\mu_k(S\cap D_j)
		\leq\varepsilon\sum_j\mu_k(D_j)
		\leq\varepsilon N_d\mu_k(B(x,(1+C)t)).
	\end{equation}
	Using the doubling property of the measure $\mu_k$ proves \eqref{eq:thin_enlarged}. The particular cases follow by applying the above estimate with $c=1$ and taking $t=r_p(x)$ and $t=1$, respectively.
\end{proof}

\subsection{Radial translations and kernels}\label{subsec:kernels}
We first present some basic facts about Dunkl radial translations. We use the convention
\[
 \F(\tau_x f)(\xi)=E_k(x,-i\xi)\F f(\xi).
\]
For $k=0$, this gives $\tau_x f(y)=f(y-x)$. For a radial bounded Borel function $f$, the positive radial product formula represents $\tau_xf(y)$ as an average of the radial profile of $f$. More precisely, for a radial function
$f(z)=\widetilde f(|z|)$, the radial product formula provides a
probability measure $\nu_{x,y}$ on $[0,\infty)$ such that
\[
\tau_x f(y)
=
\int_0^\infty \widetilde f(r)\,
d\nu_{x,y}(r).
\]
The support of this probability measure is contained
in the interval
\[
[d_G(x,y),D_G(x,y)],
\]
where
\[
d_G(x,y)=\min_{\sigma\in G}|x-\sigma y|,
\qquad
D_G(x,y)=\max_{\sigma\in G}|x-\sigma y|.
\]
In particular,
\[
\nu_{x,y}\bigl([d_G(x,y),\infty)\bigr)=1.
\]

Moreover, radial translations are positive, satisfy
\begin{equation}\label{eq:radialprops}
 |\tau_x f(y)|\leq\tau_x|f|(y),\qquad
 \tau_xf(y)=\tau_yf(x),\qquad
 \int_{\R^d}\tau_xf(y)\dd\mu_k(y)=\int_{\R^d}f\dd\mu_k
\end{equation}
when the integral is defined, and obey the support inclusion
\begin{equation}\label{eq:radialsupport}
 \supp\tau_xf\subset\bigcup_{\sigma\in G}\overline{B(\sigma x,a)}
 \quad\text{if }\supp f\subset\overline{B(0,a)}.
\end{equation}
These facts follow from \cite{Rosler,TX}; see also \cite{DH2}. 

The following kernel estimates will play an important role in the proof of the uncertainty principle. In particular, the estimate for ball kernels follows from the heat kernel estimate in \cite{DH} and the positivity of radial Dunkl translations.

\begin{lemma}\label{lem:kernels}
Let $\varphi\in\mathcal S(\R^d)$ be radial and, for $t>0$, set $\varphi_t=t^{-Q}\varphi(\cdot/t)$. Then
\begin{align}
 &\sup_x\int|\tau_x\varphi_t(y)|\dd\mu_k(y)
 +\sup_y\int|\tau_x\varphi_t(y)|\dd\mu_k(x)\leq C_\varphi,\label{eq:kernel_mass}\\
 &|\tau_x\varphi_t(y)|\leq C_{M,\varphi} t^{-Q}
 (1+d_G(x,y)/t)^{-M}\quad(M>0).\label{eq:kernel_decay}
\end{align}
Moreover, for every integer $m\geq0$, the radial function
\[
 b_{m,t}(z)=t^{-Q}\one_{B(0,2^m t)}(z)
\]
satisfies
\begin{equation}\label{eq:ballkernel}
 0\leq\tau_x b_{m,t}(y)
 \leq\frac{C2^{mQ}}{\mu_k(B(x,2^m t))},
 \qquad
 \supp\tau_xb_{m,t}\subset\bigcup_{\sigma\in G}\overline{B(\sigma x,2^m t)}.
\end{equation}
All constants are independent of $t$, $m$, $x$, and $y$.
\end{lemma}
\begin{proof}
	We prove the three assertions separately. Throughout the
	proof, $t>0$, and all constants are independent of $t$,
	$x$, and $y$.
	
	\medskip
	\noindent
	\textit{Step 1. Uniform integral bounds.}
	
	By  \eqref{eq:radialprops} we have that for every $x\in\mathbb R^d$,
	\begin{equation}
		\begin{split}
			\int_{\mathbb R^d}
			|\tau_x\varphi_t(y)|\dd\mu_k(y)
			&\leq
			\int_{\mathbb R^d}
			\tau_x|\varphi_t|(y)\dd\mu_k(y)\\
			&=
			\int_{\mathbb R^d}
			|\varphi_t(y)|\dd\mu_k(y).
		\end{split}
	\end{equation}
	Recall that the Dunkl measure is homogeneous of degree
	$Q$, namely
	\[
	\mu_k(\lambda E)=\lambda^Q\mu_k(E),
	\quad \lambda>0.
	\]
	Using the definition
	$\varphi_t(y)=t^{-Q}\varphi(y/t)$ and the change of variables
	$y=tz$, we obtain
	\begin{equation}
		\begin{split}
			\int_{\mathbb R^d}
			|\varphi_t(y)|\dd\mu_k(y)
			&=
			t^{-Q}\int_{\mathbb R^d}
			|\varphi(y/t)|\dd\mu_k(y)\\
			&=
			\int_{\mathbb R^d}
			|\varphi(z)|\dd\mu_k(z).
		\end{split}
	\end{equation}
	The last integral is finite because $\varphi$ is a Schwartz
	function. Hence
	\begin{equation}
		\sup_{x\in\mathbb R^d}
		\int_{\mathbb R^d}
		|\tau_x\varphi_t(y)|\dd\mu_k(y)
		\leq \|\varphi\|_{L^1(\mu_k)}.
	\end{equation}
	
	To obtain the corresponding estimate with respect to
	$x$, we use the symmetry of radial translations in \eqref{eq:radialprops}:
	\begin{equation}
		\begin{split}
			\int_{\mathbb R^d}
			|\tau_x\varphi_t(y)|\dd\mu_k(x)
			&\leq
			\int_{\mathbb R^d}
			\tau_x|\varphi_t|(y)\dd\mu_k(x)\\
			&=
			\int_{\mathbb R^d}
			\tau_y|\varphi_t|(x)\dd\mu_k(x)\\
			&=
			\int_{\mathbb R^d}
			|\varphi_t(x)|\dd\mu_k(x)\\
			&=
			\|\varphi\|_{L^1(\mu_k)}.
		\end{split}
	\end{equation}
	Taking the supremum over $y$ and combining the two
	estimates yields
	\begin{equation}
		\sup_x\int_{\mathbb R^d}
		|\tau_x\varphi_t(y)|\dd\mu_k(y)
		+
		\sup_y\int_{\mathbb R^d}
		|\tau_x\varphi_t(y)|\dd\mu_k(x)
		\leq 2\|\varphi\|_{L^1(\mu_k)}.
	\end{equation}
	This proves \eqref{eq:kernel_mass}, with
	$C_\varphi=2\|\varphi\|_{L^1(\mu_k)}$.
	
	\medskip
	\noindent
	\textit{Step 2. Pointwise off-orbit decay.}
	
	We next establish \eqref{eq:kernel_decay}. The essential ingredient is
	the positive radial product formula for Dunkl
	translations.
	
	Write $\varphi(z)=\widetilde\varphi(|z|)$. Since
	$\varphi\in\mathcal S(\mathbb R^d)$, for every $M>0$
	there exists $A_{M,\varphi}>0$ such that
	\[
	|\widetilde\varphi(r)|
	\leq A_{M,\varphi}(1+r)^{-M},
	\quad r\geq0.
	\]
	Therefore, by the definition of $\varphi_t$,
	\[
	|\widetilde\varphi_t(r)|
	=
	t^{-Q}|\widetilde\varphi(r/t)|
	\leq
	A_{M,\varphi}t^{-Q}(1+r/t)^{-M}.
	\]
	
	Applying the radial product formula to $\varphi_t$ and
	using the fact that $\nu_{x,y}$ is a positive
	probability measure, we obtain
	\begin{equation}
		\begin{split}
			|\tau_x\varphi_t(y)|
			&=
			\left|
			\int_0^\infty
			\widetilde\varphi_t(r)\dd\nu_{x,y}(r)
			\right|\\
			&\leq
			\int_0^\infty
			|\widetilde\varphi_t(r)|\dd\nu_{x,y}(r)\\
			&\leq
			A_{M,\varphi}t^{-Q}
			\int_{d_G(x,y)}^\infty
			(1+r/t)^{-M}\dd\nu_{x,y}(r).
		\end{split}
	\end{equation}
	
	Since $r\mapsto(1+r/t)^{-M}$ is decreasing and
	$r\geq d_G(x,y)$ on the support of $\nu_{x,y}$, we have
	\[
	(1+r/t)^{-M}
	\leq
	(1+d_G(x,y)/t)^{-M}.
	\]
	It follows that
	\begin{equation}
		\begin{split}
			|\tau_x\varphi_t(y)|
			&\leq
			A_{M,\varphi}t^{-Q}
			(1+d_G(x,y)/t)^{-M}
			\int_0^\infty \dd\nu_{x,y}(r)\\
			&=
			A_{M,\varphi}t^{-Q}
			(1+d_G(x,y)/t)^{-M}.
		\end{split}
	\end{equation}
	Here the last equality uses
	$\nu_{x,y}([0,\infty))=1$. Since $M>0$ was arbitrary, this proves \eqref{eq:kernel_decay}.
	
	\medskip
	\noindent
	\textit{Step 3. Bounds and support of the translated
		characteristic functions.}
	
	Fix an integer $m\geq0$, and set
	\[
	a=2^m t.
	\]
	Then
	\begin{equation}
		b_{m,t}(z)=t^{-Q}\mathbf 1_{B(0,a)}(z).
	\end{equation}
	In particular, $b_{m,t}$ is radial and nonnegative,
	so the positivity of radial Dunkl translations gives
	\[
	\tau_x b_{m,t}(y)\geq0.
	\]
	
	We compare $b_{m,t}$ with a suitable Dunkl heat
	kernel. For $u>0$, define
	\begin{equation}
		h_u(z)=c_k(2u)^{-Q/2}e^{-|z|^2/(4u)}\quad(u>0).
	\end{equation}
	By the definition of $c_k$ and the homogeneity of
	$\mu_k$, the change of variables
	$z=\sqrt{2u}\,w$ gives
	\begin{equation}
		\begin{split}
			\int_{\mathbb R^d}h_u(z)\dd\mu_k(z)
			&=
			c_k(2u)^{-Q/2}
			\int_{\mathbb R^d}
			e^{-|z|^2/(4u)}\dd\mu_k(z)\\
			&=
			c_k\int_{\mathbb R^d}
			e^{-|w|^2/2}\dd\mu_k(w)\\
			&=1.
		\end{split}
	\end{equation}
	
	The standard Dunkl heat-kernel estimate
	(see \cite[Eq.~(1.7)]{DH}) implies that, for all
	$x,y\in\mathbb R^d$ and $u>0$,
	\begin{equation}
		\label{eq:heat_kernel_estimate}
		0\leq \tau_x h_u(y)
		\leq
		\frac{C}
		{\mu_k(B(x,\sqrt{u}))}.
	\end{equation}
	Indeed, this is obtained from the cited heat-kernel
	bound by discarding its additional off-diagonal decay
	factors, all of which are bounded by one.
	
	We now choose $u=a^2$. If $|z|<a$, then
	\[
	\frac{|z|^2}{4a^2}\leq\frac14,
	\]
	and hence
	\begin{equation}
		\begin{split}
			h_{a^2}(z)
			&=
			c_k(2a^2)^{-Q/2}
			e^{-|z|^2/(4a^2)}\\
			&\geq
			c_k\,2^{-Q/2}e^{-1/4}a^{-Q}.
		\end{split}
	\end{equation}
	Consequently, for every $z\in\mathbb R^d$,
	\begin{equation}
		\mathbf 1_{B(0,a)}(z)
		\leq C a^Q h_{a^2}(z),
	\end{equation}
	where $C$ depends only on the Dunkl root data and
	the normalization constant. Multiplying this inequality by $t^{-Q}$ yields
	\begin{equation}
		\begin{split}
			b_{m,t}(z)
			&=
			t^{-Q}\mathbf 1_{B(0,a)}(z)\\
			&\leq
			C\left(\frac{a}{t}\right)^Q h_{a^2}(z)\\
			&=
			C2^{mQ}h_{a^2}(z).
		\end{split}
	\end{equation}
	Both $b_{m,t}$ and $h_{a^2}$ are radial. Therefore,
	by the linearity and positivity of radial Dunkl
	translations,
	\begin{equation}
		0\leq
		\tau_xb_{m,t}(y)
		\leq
		C2^{mQ}\tau_xh_{a^2}(y).
	\end{equation}
	Applying the heat-kernel estimate \eqref{eq:heat_kernel_estimate} with $u=a^2$,
	we obtain
	\begin{equation}
		\begin{split}
			0\leq\tau_xb_{m,t}(y)
			&\leq
			C2^{mQ}
			\frac{1}{\mu_k(B(x,\sqrt{a^2}))}\\
			&=
			\frac{C2^{mQ}}{\mu_k(B(x,a))}\\
			&=
			\frac{C2^{mQ}}
			{\mu_k(B(x,2^m t))}.
		\end{split}
	\end{equation}
	This proves the pointwise estimate in \eqref{eq:ballkernel}.
	
	Finally, the support assertion follows directly from \eqref{eq:radialsupport}.
\end{proof}

\subsection{The fixed-scale spectral input}\label{subsec:LS}
In the process of establishing the observability inequality for the Dunkl heat equation, we employ the following Logvinenko--Sereda theorem in the Dunkl setting.
\begin{proposition}[Dunkl--Logvinenko--Sereda inequality, \cite{ZWD}]\label{prop:LS}
Suppose $\OO$ is $(\eta,\ell;\mu_k)$-thick for fixed $\eta,\ell>0$. There is $K\geq1$, depending only on $\eta,\ell,R,k,d$, such that
\begin{equation}\label{eq:LS}
 \norm{f}_2^2\leq K e^{K N}\norm{\one_\OO f}_2^2
 \quad\text{if }\supp\F f\subset\overline{B(0,N)},\quad N>0.
\end{equation}
\end{proposition}

 By Lemma~\ref{lem:scale}, all observation sets in Theorem~\ref{thm:main} have, after the density threshold is fixed sufficiently close to one, a common positive density at radius one. Thus the constant in \eqref{eq:LS} is uniform for those sets. 

\section{Uncertainty at complementary scales}\label{sec:uncertainty}
In this section, we give the proof of Theorem~\ref{thm:uncertainty}, i.e., the uncertainty principle at complementary scales. Our proof draws inspiration from \cite{SVW} and \cite{ZXD}. The main difference is that we generalize the scale pair governing the decaying densities of the two thin sets from $(r_1,r_1)$ to the complementary pair $(r_p,r_{1/p})$.

We first establish two integral kernel representations for radial Dunkl multipliers and multiplication operators, which are direct consequences of the Dunkl convolution formula in \cite{TX}.
\begin{lemma}
	\label{lem:kernel_representation}
	Let $m,\psi\in\mathcal S(\R^d)$ be radial functions and set $\varphi=\F^{-1}m$. Then, for every $f,g\in L_k^2$, we have
	\begin{equation}\label{eq:multiplier_kernel}
		\big[\F^{-1}(m\F f)\big](x)
		=
		c_k\int_{\R^d}
		\tau_x\varphi(y)f(y)\dd\mu_k(y),
	\end{equation}
	and
	\begin{equation}\label{eq:multiplication_kernel}
		\big[\F(\psi\F^{-1}g)\big](\xi)
		=
		c_k\int_{\R^d}
		\tau_\xi(\F\psi)(\eta)g(\eta)\dd\mu_k(\eta).
	\end{equation}
	Both identities are understood in $L_k^2$.
\end{lemma}
\begin{proof}
	Recall that, with our normalization, the Dunkl convolution of two functions $u,v\in L_k^2$ is given by (see \cite[Definition~3.5]{TX})
	\begin{equation}
		(u*_kv)(x)
		=
		c_k\int_{\R^d}
		u(y)\tau_xv^\vee(y)\dd\mu_k(y),
	\end{equation}
	where $v^\vee(y)=v(-y)$. Since Dunkl translations are bounded on $L_k^2$, the integral is absolutely convergent by the Cauchy--Schwarz inequality. Moreover, the Dunkl convolution formula yields
	\begin{equation}
		u*_kv
		=
		\F^{-1}\big((\F u)(\F v)\big),
	\end{equation}
	where the inverse transform is understood in the integral sense.
	
	Since $m,\psi\in L_k^2\cap L^\infty$ and $\F f,\F g\in L_k^2$, we have
	\begin{equation}
		m\F f,\ \psi\F g\in L_k^1\cap L_k^2.
	\end{equation}
	For these functions, the integral representation of the inverse Dunkl transform agrees almost everywhere with its $L_k^2$ realization.
	
	Since the inverse Dunkl transform preserves radial Schwartz functions, $\varphi$ is radial and belongs to $\mathcal S(\R^d)$. In particular, $\varphi^\vee=\varphi$ and $\F\varphi=m$. Hence,
	\begin{equation}
		\begin{split}
			\F^{-1}(m\F f)(x)
			&=\F^{-1}\big((\F f)(\F\varphi)\big)(x)\\
			&=(f*_k\varphi)(x)\\
			&=c_k\int_{\R^d}
			\tau_x\varphi(y)f(y)\dd\mu_k(y),
		\end{split}
	\end{equation}
	which proves \eqref{eq:multiplier_kernel}.
	
	To prove \eqref{eq:multiplication_kernel}, let $\mathcal R$ denote the reflection operator defined by $\mathcal Rg(x)=g(-x)$. The Dunkl inversion formula gives
	\begin{equation}
		\F^2=\mathcal R,
		\qquad
		\mathcal R\F^{-1}=\F.
	\end{equation}
	Since $\psi$ is radial, multiplication by $\psi$ commutes with $\mathcal R$. Identifying $\psi$ with the corresponding multiplication operator, we obtain
	\begin{equation}
		\begin{split}
			\F\psi\F^{-1}
			&=\F^{-1}\mathcal R\psi\F^{-1}\\
			&=\F^{-1}\psi\mathcal R\F^{-1}\\
			&=\F^{-1}\psi\F.
		\end{split}
	\end{equation}
	Furthermore, the radiality of $\psi$ implies that
	\begin{equation}
		\F^{-1}\psi=\F\psi.
	\end{equation}
	Applying \eqref{eq:multiplier_kernel} with $m=\psi$ and $f=g$, we obtain
	\begin{equation}
		\begin{split}
			\big[\F(\psi\F^{-1}g)\big](\xi)
			&=\big[\F^{-1}(\psi\F g)\big](\xi)\\
			&=c_k\int_{\R^d}
			\tau_\xi(\F^{-1}\psi)(\eta)
			g(\eta)\dd\mu_k(\eta)\\
			&=c_k\int_{\R^d}
			\tau_\xi(\F\psi)(\eta)
			g(\eta)\dd\mu_k(\eta),
		\end{split}
	\end{equation}
	which proves \eqref{eq:multiplication_kernel} and completes the proof.
\end{proof}

We next establish a kernel mass estimate on thin sets.

\begin{lemma}\label{lem:thin_kernel}
Let $p,c>0$, let $S$ be $(\varepsilon,r_p;\mu_k)$-thin, and let $\varphi$ be radial and Schwartz. If $t\geq c r_p(x)$, then
\begin{equation}\label{eq:thin_kernel}
 \int_S|\tau_x\varphi_t(y)|\dd\mu_k(y)\leq C_{p,c,\varphi}\varepsilon,
\end{equation}
where $\varphi_t$ is defined in Lemma~\ref{lem:kernels}.
\end{lemma}
\begin{proof}
	Fix $M>Q$. Since $\varphi$ is a radial Schwartz function,
	its rapid decay yields
	\begin{equation}
		\label{eq:Schwartz_decay}
		|\varphi(z)|
		\leq C_M\sum_{m\geq0}
		2^{-mM}\one_{B(0,2^m)}(z).
	\end{equation}
	Indeed, the sum on the right is comparable to
	$(1+|z|)^{-M}$.
	
	For $m\geq0$, set
	\[
	b_{m,t}(z)=t^{-Q}\one_{B(0,2^m t)}(z).
	\]
	By rescaling the inequality \eqref{eq:Schwartz_decay} and using the
	positivity of Dunkl translations on radial functions,
	we obtain
	\begin{equation}
		|\tau_x\varphi_t(y)|
		\leq \tau_x|\varphi_t|(y)
		\leq C_M\sum_{m\geq0}
		2^{-mM}\tau_x b_{m,t}(y).
	\end{equation}
	The kernel estimate \eqref{eq:ballkernel}, together
	with its support assertion, gives
	\begin{equation}
		0\leq\tau_x b_{m,t}(y)
		\leq
		\frac{C2^{mQ}}{\mu_k(B(x,2^m t))}
		\sum_{\sigma\in G}\one_{B(\sigma x,2^m t)}(y).
	\end{equation}
	Consequently,
	\begin{equation}
		\begin{split}
			\int_S|\tau_x\varphi_t(y)|\dd\mu_k(y)
			&\leq\int_S\tau_x|\varphi_t|(y)\dd\mu_k(y)\\
			&\leq C_M\sum_{m\geq0}
			\frac{2^{-m(M-Q)}}{\mu_k(B(x,2^m t))}
			\sum_{\sigma\in G}
			\mu_k(S\cap B(\sigma x,2^m t)).
		\end{split}
	\end{equation}
	It remains to estimate the measures in the last sum.
	Since $G$ consists of orthogonal transformations,
	$r_p(\sigma x)=r_p(x)$ for every $\sigma\in G$. Thus
	\[
	2^m t\geq t\geq c r_p(x)=c r_p(\sigma x).
	\]
	As $S$ is $(\varepsilon,r_p;\mu_k)$-thin,
	Lemma~\ref{lem:scale}, applied with $\rho=r_p$
	at the center $\sigma x$ and radius $2^m t$, implies
	\begin{equation}
		\mu_k(S\cap B(\sigma x,2^m t))
		\leq C_{p,c}\varepsilon\,
		\mu_k(B(\sigma x,2^m t)).
	\end{equation}
	Moreover, the $G$-invariance of $\mu_k$ gives
	\begin{equation}
		\mu_k(B(\sigma x,2^m t))
		=\mu_k(B(x,2^m t)).
	\end{equation}
	Substituting these estimates into the preceding
	integral inequality, we conclude that
	\begin{equation}
		\begin{split}
			\int_S|\tau_x\varphi_t(y)|\dd\mu_k(y)
			&\leq C_{p,c,M}|G|\varepsilon
			\sum_{m\geq0}2^{-m(M-Q)}\\
			&\leq C_{p,c,\varphi}\varepsilon,
		\end{split}
	\end{equation}
	where the series converges since $M>Q$.
	The constant is independent of $x$, $t$ and $S$.
	Notice that no $G$-invariance assumption on $S$
	is required.
\end{proof}

\begin{proof}[Proof of Theorem~\ref{thm:uncertainty}]
We construct a bounded splitting of the identity. The physical partition has scale $2^j$, whereas its associated smoothing multipliers have scale $2^{pj}$.

\medskip\noindent\emph{Step 1: finite decompositions and their kernels.}
Choose a radial $\chi\in C_c^\infty(\R^d)$, nonincreasing as a function of the radius, such that $0\leq\chi\leq1$, $\chi=1$ on $B(0,1)$, and $\chi=0$ outside $B(0,2)$. Put $\varphi=\F^{-1}\chi$. It is radial and Schwartz; since $\chi$ is even, also $\varphi=\F\chi$. Define
\begin{align*}
 &\chi_j(x)=\chi(2^{-j}x),\qquad
 \psi_0=\chi_0,\qquad \psi_j=\chi_j-\chi_{j-1}\quad(j\geq1),\\
 &m_j(\eta)=\chi(2^{-pj}\eta),\qquad
 C_j=\F^{-1}m_j\F,\qquad
 \theta_i=m_i-m_{i-1}\quad(i\geq1).
\end{align*}
The functions $\psi_j,\theta_i$ are nonnegative, and
\begin{equation}\label{eq:partitions}
 \sum_{j=0}^N\psi_j=\chi_N,\quad
 \sum_{j\geq0}\psi_j=1,\quad
 \sum_{i>j}\theta_i=1-m_j.
\end{equation}
Their supports satisfy
\begin{equation}\label{eq:annular_supports}
 \supp\psi_j\subset\{2^{j-1}\leq|x|\leq2^{j+1}\}\ (j\geq1),
 \qquad
 \supp\theta_i\subset\{2^{p(i-1)}\leq|\eta|\leq2^{pi+1}\}.
\end{equation}
For an integer $N\geq0$, set
\begin{equation}
	 L_Nf=\sum_{j=0}^N\psi_j C_jf,\qquad
	R_Nf=\sum_{j=0}^N\psi_j(I-C_j)f.
\end{equation}
Thus $L_N+R_N$ is multiplication by $\chi_N$.

We now derive the integral kernels of $L_N$ and
$\mathcal F_k R_N\mathcal F_k^{-1}$.

Recall that $\varphi=\mathcal F_k^{-1}\chi$ and that
$\varphi_t(y)=t^{-Q}\varphi(y/t)$ for $t>0$.
By the scaling property of the Dunkl transform,
\begin{equation}
	\begin{split}
		\mathcal F_k^{-1}(m_j)(y)
		&=\mathcal F_k^{-1}
		\bigl(\chi(2^{-pj}\cdot)\bigr)(y)\\
		&=2^{pjQ}\varphi(2^{pj}y)
		=\varphi_{2^{-pj}}(y).
	\end{split}
\end{equation}
Since $\varphi_{2^{-pj}}$ is radial and Schwartz, the integral kernel representation for radial multipliers in Lemma~\ref{lem:kernel_representation} yields
\begin{equation}
	\begin{split}
		C_jf(x)
		&=c_k\int_{\mathbb R^d}
		\tau_x(\mathcal F_k^{-1}m_j)(y)
		f(y)\dd\mu_k(y)\\
		&=c_k\int_{\mathbb R^d}
		\tau_x\varphi_{2^{-pj}}(y)
		f(y)\dd\mu_k(y).
	\end{split}
\end{equation}
Consequently, for $f\in\mathcal S(\mathbb R^d)$,
\begin{equation}
	\begin{split}
		L_Nf(x)
		&=\sum_{j=0}^{N}\psi_j(x)C_jf(x)\\
		&=c_k\sum_{j=0}^{N}\psi_j(x)
		\int_{\mathbb R^d}
		\tau_x\varphi_{2^{-pj}}(y)
		f(y)\dd\mu_k(y)\\
		&=c_k\int_{\mathbb R^d}
		\left(
		\sum_{j=0}^{N}
		\psi_j(x)\tau_x\varphi_{2^{-pj}}(y)
		\right)f(y)\dd\mu_k(y).
	\end{split}
\end{equation}
The interchange of the sum and the integral
is immediate because the sum is finite.
Thus $L_N$ has the kernel
\begin{equation}
	\label{eq:def_K_N}
	K_N(x,y)
	=c_k\sum_{j=0}^{N}
	\psi_j(x)\tau_x\varphi_{2^{-pj}}(y).
\end{equation}

We next derive the kernel of
$\mathcal F_kR_N\mathcal F_k^{-1}$.
The essential point is to rewrite $R_N$
using the telescoping identity for
the frequency cutoffs.

Recall that $\theta_i=m_i-m_{i-1}$ and
\[
1-m_j(\eta)
=\sum_{i=j+1}^{\infty}\theta_i(\eta).
\]
Let $g\in C_c^\infty(\mathbb R^d)$.
Using the definition of $R_N$, we have
\begin{equation}
	\begin{split}
		\mathcal F_kR_N\mathcal F_k^{-1}g
		&=\sum_{j=0}^{N}
		\mathcal F_k\left[
		\psi_j\mathcal F_k^{-1}
		\bigl((1-m_j)g\bigr)\right]\\
		&=\sum_{j=0}^{N}\sum_{i=j+1}^{\infty}
		\mathcal F_k\left[
		\psi_j\mathcal F_k^{-1}
		(\theta_i g)\right].
	\end{split}
\end{equation}
Because $g$ has compact support and the
supports of $\theta_i$ move to infinity
as $i\to\infty$, only finitely many terms
are nonzero. We may therefore interchange
the two sums. This gives
\begin{equation}
	\label{eq:R_N_decomp}
	\begin{split}
		\mathcal F_kR_N\mathcal F_k^{-1}g
		&=\sum_{i=1}^{\infty}
		\mathcal F_k\left[
		\left(
		\sum_{j=0}^{\min(i-1,N)}\psi_j
		\right)
		\mathcal F_k^{-1}(\theta_i g)
		\right]\\
		&=\sum_{i=1}^{\infty}
		\mathcal F_k\left[
		\chi_{\min(i-1,N)}
		\mathcal F_k^{-1}(\theta_i g)
		\right],
	\end{split}
\end{equation}
where the last equality follows from the telescoping identity in \eqref{eq:partitions}.

It remains to express each term as an
integral operator. Since $\varphi=\mathcal F_k^{-1}\chi=\mathcal F_k\chi,$
the scaling property gives, for every integer $j\geq0$,
\begin{equation}
	\begin{split}
		\mathcal F_k(\chi_j)(\eta)
		&=\mathcal F_k
		\bigl(\chi(2^{-j}\cdot)\bigr)(\eta)\\
		&=2^{jQ}\varphi(2^j\eta)
		=\varphi_{2^{-j}}(\eta).
	\end{split}
\end{equation}
Applying the integral kernel representation for radial multiplication operators in Lemma~\ref{lem:kernel_representation}, we obtain
\begin{equation}
	\begin{split}
		\mathcal F_k\left[
		\chi_{\min(i-1,N)}
		\mathcal F_k^{-1}(\theta_i g)
		\right](\xi)
		&=c_k\int_{\mathbb R^d}
		\tau_\xi
		(\mathcal F_k\chi_{\min(i-1,N)})(\eta)
		\theta_i(\eta)g(\eta)\dd\mu_k(\eta)\\
		&=c_k\int_{\mathbb R^d}
		\tau_\xi
		\varphi_{2^{-\min(i-1,N)}}(\eta)
		\theta_i(\eta)g(\eta)\dd\mu_k(\eta).
	\end{split}
\end{equation}
Substituting this expression into \eqref{eq:R_N_decomp} yields
\begin{equation}
	\begin{split}
		(\mathcal F_kR_N\mathcal F_k^{-1}g)(\xi)
		&=c_k\sum_{i=1}^{\infty}
		\int_{\mathbb R^d}
		\theta_i(\eta)
		\tau_\xi
		\varphi_{2^{-\min(i-1,N)}}(\eta)
		g(\eta)\dd\mu_k(\eta)\\
		&=c_k\int_{\mathbb R^d}
		\left(
		\sum_{i=1}^{\infty}
		\theta_i(\eta)
		\tau_\xi
		\varphi_{2^{-\min(i-1,N)}}(\eta)
		\right)
		g(\eta)\dd\mu_k(\eta).
	\end{split}
\end{equation}
Therefore, the integral kernel of
$\mathcal F_kR_N\mathcal F_k^{-1}$
is given by
\begin{equation}
	\label{eq:def_M_N}
	M_N(\xi,\eta)
	=c_k\sum_{i=1}^{\infty}
	\theta_i(\eta)
	\tau_\xi
	\varphi_{2^{-\min(i-1,N)}}(\eta).
\end{equation}

The preceding computation is exact
for compactly supported smooth
functions in the transform variables.
For each fixed $\eta$, the sum defining
$M_N(\xi,\eta)$ is finite.
The uniform Schur estimates established
in the next step ensure that this kernel
defines a bounded integral operator on
$L_k^2$. By density, its action agrees
with $\mathcal F_kR_N\mathcal F_k^{-1}$
on all of $L_k^2$.

\medskip\noindent\emph{Step 2: uniform Schur estimates.}
We show that both kernels $K_N$ and $M_N$ have bounded row and column integrals, independently of $N$. Throughout this
step, $C$, $C_p$, and $C_{p,M}$ may change from line to line but are
independent of $N$ and of the variables in the corresponding suprema.
We absorb the fixed normalization constant $c_k$ into these constants.

We shall repeatedly use \eqref{eq:kernel_mass} and \eqref{eq:kernel_decay}. We also recall that $G$ acts by orthogonal transformations, so the
reverse triangle inequality gives
\[
d_G(x,y)=\min_{\sigma\in G}|x-\sigma y|
\ge\bigl||x|-|y|\bigr|.
\]
By the homogeneity of $\mu_k$ and the support relations \eqref{eq:annular_supports},
\[
\mu_k(\operatorname{supp}\psi_j)\le C2^{jQ}
\quad(j\ge1),
\qquad
\mu_k(\operatorname{supp}\theta_i)\le C2^{piQ}
\quad(i\ge1).
\]

For the row integral of $K_N$, by \eqref{eq:def_K_N}, \eqref{eq:kernel_mass}, and
$\sum_{j=0}^N\psi_j=\chi_N\le1$ we have that, for every $x$,
\begin{equation}
	\begin{split}
		\int_{\mathbb R^d}|K_N(x,y)|\dd\mu_k(y)
		&\le C\sum_{j=0}^N\psi_j(x)
		\int_{\mathbb R^d}|\tau_x\varphi_{2^{-pj}}(y)|\dd\mu_k(y)\\
		&\le C\sum_{j=0}^N\psi_j(x)
		\le C.
	\end{split}
\end{equation}
Consequently, the row integral of $K_N$ is bounded uniformly in $N$.

For the column integral of $K_N$, fix $y\in\mathbb R^d$ and define
\[
\mathcal J_y
=\{j\ge1:2^{j-2}\le|y|\le2^{j+2}\}.
\]
Since the interval of admissible values of $j$ has length four, it contains at most five integers. Thus $\#\mathcal J_y\leq 5$, where $\#$ denotes the cardinality of a set. Moreover, $\mathcal J_0=\emptyset$. For $j\in\mathcal J_y$, symmetry of the radial Dunkl translation,
$\tau_x\varphi_t(y)=\tau_y\varphi_t(x)$, and \eqref{eq:kernel_mass} imply
\begin{equation}
	\int_{\mathbb R^d}\psi_j(x)
	|\tau_x\varphi_{2^{-pj}}(y)|\dd\mu_k(x)
	\le\int_{\mathbb R^d}
	|\tau_y\varphi_{2^{-pj}}(x)|\dd\mu_k(x)
	\le C.
\end{equation}
Exactly the same mass estimate handles $j=0$, since
$0\le\psi_0\le1$. It remains to estimate $j\ge1$ with $j\notin\mathcal J_y$.
If $x\in\operatorname{supp}\psi_j$, then
$2^{j-1}\le|x|\le2^{j+1}$. There are two possibilities:
\[
\begin{array}{ll}
	|y|<2^{j-2}:&
	d_G(x,y)\ge|x|-|y|\ge2^{j-2},\\[2mm]
	|y|>2^{j+2}:&
	d_G(x,y)\ge|y|-|x|\ge\tfrac12|y|.
\end{array}
\]
Thus, in both cases,
\[
d_G(x,y)\ge\tfrac14\max\{2^j,|y|\}
\ge2^{j-2}.
\]
Taking $t=2^{-pj}$ in \eqref{eq:kernel_decay} and using $M>Q$, we obtain
uniformly for such $x$,
\begin{equation}
	\begin{split}
		|\tau_x\varphi_{2^{-pj}}(y)|
		&\le C_M2^{pjQ}
		\bigl(1+2^{pj}d_G(x,y)\bigr)^{-M}\\
		&\le C_M2^{pjQ}\bigl(1+2^{(p+1)j-2}\bigr)^{-M}\\
		&\le C_{p,M}2^{pjQ-(p+1)jM}.
	\end{split}
\end{equation}
Integrating this pointwise estimate over
$\operatorname{supp}\psi_j$ gives
\begin{equation}
	\begin{split}
		\int_{\mathbb R^d}\psi_j(x)
		|\tau_x\varphi_{2^{-pj}}(y)|\dd\mu_k(x)
		&\le C_{p,M}2^{pjQ-(p+1)jM}
		\mu_k(\operatorname{supp}\psi_j)\\
		&\le C_{p,M}2^{-(p+1)j(M-Q)}.
	\end{split}
\end{equation}
Hence
\begin{equation}\label{eq:theorem14-step2-K-offdiagonal}
	\sum_{\substack{j\ge1\\j\notin\mathcal J_y}}
	\int_{\mathbb R^d}\psi_j(x)
	|\tau_x\varphi_{2^{-pj}}(y)|\dd\mu_k(x)
	\le C_{p,M}\sum_{j\ge1}2^{-(p+1)j(M-Q)}
	\le C_{p,M},\quad M>Q.
\end{equation}
Since at most five indices belong to $\mathcal J_y$, the near-scale,
far-scale, and $j=0$ contributions together show that
\begin{equation}
	\sup_{y\in\mathbb R^d}
	\int_{\mathbb R^d}|K_N(x,y)|\dd\mu_k(x)
	\le C_p
\end{equation}
with no dependence on $N$.

For the column integral of $M_N$, set $t_{i,N}=2^{-\min(i-1,N)}$. The telescoping identity in \eqref{eq:partitions} gives
\[
\sum_{i\ge1}\theta_i(\eta)=1-m_0(\eta)\le1.
\]
Then by \eqref{eq:def_M_N} and \eqref{eq:kernel_mass} we have that, for every $\eta$,
\begin{equation}
	\begin{split}
		\int_{\mathbb R^d}|M_N(\xi,\eta)|\dd\mu_k(\xi)
		&\le C\sum_{i\ge1}\theta_i(\eta)
		\int_{\mathbb R^d}|\tau_\xi\varphi_{t_{i,N}}(\eta)|
		\dd\mu_k(\xi)\\
		&\le C\sum_{i\ge1}\theta_i(\eta)
		\le C.
	\end{split}
\end{equation}

For the row integral of $M_N$, fix $\xi\in\mathbb R^d$. We first separate the indices
$i\ge N+1$. Since $t_{i,N}=2^{-N}$ for all these indices,
\eqref{eq:partitions} gives the exact identity
\begin{equation}
	\label{eq:tail_M_N}
	\begin{split}
		\sum_{i\ge N+1}\theta_i(\eta)
		\tau_\xi\varphi_{t_{i,N}}(\eta)
		&=\left(\sum_{i\ge N+1}\theta_i(\eta)\right)
		\tau_\xi\varphi_{2^{-N}}(\eta)\\
		&=(1-m_N(\eta))\tau_\xi\varphi_{2^{-N}}(\eta).
	\end{split}
\end{equation}
Since $0\le1-m_N\le1$, \eqref{eq:kernel_mass} shows that the integral of the absolute value of this entire tail is at most $C$,
uniformly in $\xi$ and $N$. For the remaining indices $1\le i\le N$, we have
$t_{i,N}=t_i:=2^{1-i}$, while \eqref{eq:annular_supports} gives
\[
\operatorname{supp}\theta_i
\subset\{\eta:2^{pi-p}\le|\eta|\le2^{pi+1}\}.
\]
Define the set of indices whose frequency shells are comparable
to $|\xi|$ by
\[
\mathcal I_\xi
=\{1\le i\le N:2^{pi-p-1}\le|\xi|\le2^{pi+2}\}.
\]
If $\xi=0$, this set is empty. Otherwise, taking base-two
logarithms shows that every $i\in\mathcal I_\xi$ satisfies
\[
\frac{\log_2|\xi|-2}{p}
\le i\le
\frac{\log_2|\xi|+p+1}{p}.
\]
The interval on the right has length $1+3/p$. Thus
\[
\#\mathcal I_\xi\le 2+\lceil3/p\rceil,
\]
a bound depending only on $p$. For each of these indices,
$0\leq\theta_i\le1$ and \eqref{eq:kernel_mass} give
\begin{equation}
	\label{eq:comparable_indices_M_N}
	\int_{\mathbb R^d}\theta_i(\eta)
	|\tau_\xi\varphi_{t_i}(\eta)|\dd\mu_k(\eta)
	\le C.
\end{equation}
Hence the sum over $i\in\mathcal I_\xi$ is bounded by $C_p$. Suppose next that $1\le i\le N$ but
$i\notin\mathcal I_\xi$. If
$|\xi|<2^{pi-p-1}$, then for
$\eta\in\operatorname{supp}\theta_i$,
\[
d_G(\xi,\eta)
\ge|\eta|-|\xi|\ge2^{pi-p-1}.
\]
If $|\xi|>2^{pi+2}$, then
\[
d_G(\xi,\eta)
\ge|\xi|-|\eta|\ge2^{pi+1}.
\]
Consequently, in either case,
\[
d_G(\xi,\eta)\ge c_p2^{pi},
\quad c_p:=2^{-p-1}>0.
\]
Using \eqref{eq:kernel_decay}, $t_i=2^{1-i}$, and the support estimate for
$\theta_i$, we therefore obtain, for any fixed $M>Q$,
\begin{equation}
	\label{eq:noncomparable_indices_M_N}
	\begin{split}
		&\int_{\mathbb R^d}\theta_i(\eta)
		|\tau_\xi\varphi_{2^{1-i}}(\eta)|\dd\mu_k(\eta)\\
		&\quad\le C_M 2^{(i-1)Q}
		\bigl(1+c_p2^{pi+i-1}\bigr)^{-M}
		\mu_k(\operatorname{supp}\theta_i)\\
		&\quad\le C_{p,M}
		2^{(i-1)Q-(p+1)iM}\,2^{piQ}\\
		&\quad\le C_{p,M}2^{-(p+1)i(M-Q)}.
	\end{split}
\end{equation}
The last expression is summable over all $i\ge1$, with a bound independent of $\xi$ and $N$. Combining the tail in \eqref{eq:tail_M_N}, the finitely
many comparable indices in \eqref{eq:comparable_indices_M_N}, and the noncomparable indices in \eqref{eq:noncomparable_indices_M_N} yields
\begin{equation}
	\sup_{\xi\in\mathbb R^d}
	\int_{\mathbb R^d}|M_N(\xi,\eta)|\dd\mu_k(\eta)
	\le C_p.
\end{equation}

We have now proved all four Schur estimates:
\begin{align}
	&\sup_x\int_{\mathbb R^d}|K_N(x,y)|\dd\mu_k(y)
	+\sup_y\int_{\mathbb R^d}|K_N(x,y)|\dd\mu_k(x)
	\le C_p, \label{eq:schur_uniform_K_N}\\
	&\sup_\xi\int_{\mathbb R^d}|M_N(\xi,\eta)|\dd\mu_k(\eta)
	+\sup_\eta\int_{\mathbb R^d}|M_N(\xi,\eta)|\dd\mu_k(\xi)
	\le C_p \label{eq:schur_uniform_M_N}.
\end{align}
All constants are uniform for integers $N\ge0$. Therefore the Schur test applies to the integral operators with kernels $K_N$ and $M_N$, and in particular
\begin{equation}
	\sup_{N\ge0}\bigl(\|L_N\|_{L_k^2\to L_k^2}
	+\|\mathcal F_kR_N\mathcal F_k^{-1}\|_{L_k^2\to L_k^2}\bigr)
	\le C_p.
\end{equation}
This completes Step~2.

\medskip\noindent\emph{Step 3: small Schur integrals on thin sets.}
We now improve one of the two Schur bounds for each kernel by using the thinness of $S$ and $\Sigma$. Throughout this step, the constants are independent of $N$ and $\varepsilon$.

First consider the kernel $K_N$. Write
$t_j=2^{-pj}$. If $j=0$, then $t_0=1\geq 2^{-p}r_p(x)$ for every $x$.
For $j\geq1$, the support property \eqref{eq:annular_supports} shows that
$\psi_j(x)\neq0$ implies $|x|\geq2^{j-1}\geq1$. Consequently,
\begin{equation}\label{eq:step3_physical_scale}
	r_p(x)=|x|^{-p}\leq 2^{-p(j-1)}=2^p t_j,
	\qquad\text{hence}\qquad t_j\geq2^{-p}r_p(x).
\end{equation}
Thus, whenever $\psi_j(x)\neq0$, Lemma~\ref{lem:thin_kernel},
applied with $c=2^{-p}$, gives
\begin{equation}\label{eq:step3_physical_lemma}
	\int_S\bigl|\tau_x\varphi_{t_j}(y)\bigr|\dd\mu_k(y)
	\leq C_p\varepsilon.
\end{equation}
Since $\psi_j\geq0$ and
$\sum_{j=0}^N\psi_j(x)=\chi_N(x)\leq1$, the triangle inequality and \eqref{eq:def_K_N} yield
\begin{equation}
	\begin{split}
		\label{eq:step3_L_small_row}
		\int_S|K_N(x,y)|\dd\mu_k(y)
		&\leq c_k\sum_{j=0}^N\psi_j(x)
		\int_S\bigl|\tau_x\varphi_{t_j}(y)\bigr|\dd\mu_k(y)\\
		&\leq C_p\varepsilon\sum_{j=0}^N\psi_j(x)
		\leq C_p\varepsilon.
	\end{split}
\end{equation}
Taking the supremum over $x$ proves the required small row integral for $K_N$ restricted to $S$.

Next consider $M_N$. For $i\geq1$ set
$t_{i,N}=2^{-\min(i-1,N)}$. Recall that
$\theta_i=m_i-m_{i-1}$, where
$m_j(\eta)=\chi(2^{-pj}\eta)$. By \eqref{eq:annular_supports} we have that on the support of $\theta_i$,
\begin{equation}\label{eq:step3_transform_scale}
	r_{1/p}(\eta)=|\eta|^{-1/p}\leq2^{1-i}
	\leq2^{-\min(i-1,N)}=t_{i,N}.
\end{equation}
The symmetry of radial Dunkl translations in \eqref{eq:radialprops} therefore allows us to apply Lemma~\ref{lem:thin_kernel} with $p$ replaced by $1/p$, with center $\eta$ and $c=1$. For each $i$ such that $\theta_i(\eta)\neq0$, we obtain
\begin{equation}
	\label{eq:step3_transform_lemma}
	\int_\Sigma\bigl|\tau_\xi\varphi_{t_{i,N}}(\eta)\bigr|
	\dd\mu_k(\xi)
	=\int_\Sigma\bigl|\tau_\eta\varphi_{t_{i,N}}(\xi)\bigr|
	\dd\mu_k(\xi)
	\leq C_p\varepsilon.
\end{equation}
Hence by \eqref{eq:def_M_N} and the telescoping identity
$\sum_{i\geq1}\theta_i(\eta)=1-m_0(\eta)\leq1$ we conclude that
\begin{equation}
	\label{eq:step3_M_small_column}
	\begin{split}
		\int_\Sigma|M_N(\xi,\eta)|\dd\mu_k(\xi)
		&\leq c_k\sum_{i\geq1}\theta_i(\eta)
		\int_\Sigma\bigl|\tau_\xi\varphi_{t_{i,N}}(\eta)\bigr|
		\dd\mu_k(\xi)\\
		&\leq C_p\varepsilon\sum_{i\geq1}\theta_i(\eta)
		\leq C_p\varepsilon.
	\end{split}
\end{equation}
Taking the supremum over $\eta$ gives the required
small column integral for $M_N$ restricted to $\Sigma$.

It remains to pass from kernel estimates to operator norms. The kernel of $L_N\one_S$ is $K_N(x,y)\one_S(y)$; thus \eqref{eq:step3_L_small_row} and the unrestricted column estimate \eqref{eq:schur_uniform_K_N} imply
\begin{equation}
	\label{eq:step3_L_schur_pair}
	\sup_x\int\!|K_N(x,y)|\one_S(y)\dd\mu_k(y)
	\leq C_p\varepsilon,
	\qquad
	\sup_y\int\!|K_N(x,y)|\one_S(y)\dd\mu_k(x)
	\leq C_p.
\end{equation}
Likewise, the kernel of $\one_\Sigma\F R_N\F^{-1}$ is
$\one_\Sigma(\xi)M_N(\xi,\eta)$. The unrestricted row estimate \eqref{eq:schur_uniform_M_N} and \eqref{eq:step3_M_small_column} give
\begin{equation}
	\label{eq:step3_M_schur_pair}
	\sup_\xi\int\!\one_\Sigma(\xi)|M_N(\xi,\eta)|
	\dd\mu_k(\eta)\leq C_p,
	\qquad
	\sup_\eta\int\!\one_\Sigma(\xi)|M_N(\xi,\eta)|
	\dd\mu_k(\xi)\leq C_p\varepsilon.
\end{equation}
By Schur's test, an integral kernel whose row and column integrals
are bounded by $A$ and $B$, respectively, defines an operator on
$L^2(\mu_k)$ of norm at most $\sqrt{AB}$. Applying this fact to
\eqref{eq:step3_L_schur_pair} and \eqref{eq:step3_M_schur_pair}
proves
\begin{equation}\label{eq:small_schur}
	\norm{L_N\one_S}_{2\to2}\leq C_p\sqrt\varepsilon,
	\qquad
	\norm{\one_\Sigma\F R_N\F^{-1}}_{2\to2}
	\leq C_p\sqrt\varepsilon.
\end{equation}
This concludes Step~3.

\medskip\noindent\emph{Step 4: the limiting splitting.}
The proof of \eqref{eq:schur_uniform_K_N} also bounds the positive kernel
\[
 K^+(x,y)=c_k\sum_{j\geq0}\psi_j(x)
 |\tau_x\varphi_{2^{-pj}}(y)|
\]
in both Schur integrals. Its integral operator is therefore bounded on $L_k^2$. Hence for $f\in L_k^2$, $|L_Nf|$ is dominated by $K^+|f|$. Dominated convergence in $L_k^2$ gives $L_Nf\to Lf$ for a bounded operator $L$. Since $\chi_N f\to f$ and $L_N+R_N=\chi_N$, also $R_Nf\to Rf=f-Lf$. Thus the estimates \eqref{eq:small_schur} pass to these strong limits, i.e., we have
\begin{equation}
	\norm{L\one_S}_{2\to2}\leq C_p\sqrt\varepsilon,
	\qquad
	\norm{\one_\Sigma\F R\F^{-1}}_{2\to2}
	\leq C_p\sqrt\varepsilon.
\end{equation}
As a result,
\begin{equation}
	\begin{split}
		 \norm{\one_\Sigma\F\one_S}_{2\to2}
		 &=\norm{\one_\Sigma\F(L+R)\one_S}_{2\to2}\\
		 &\leq\norm{\one_\Sigma\F L\one_S}_{2\to2}
		 +\norm{(\one_\Sigma\F R\F^{-1})\F\one_S}_{2\to2}\\
		 &\leq\norm{L\one_S}_{2\to2}+\norm{\one_\Sigma\F R\F^{-1}}_{2\to2}\\
		&\leq C_p\sqrt\varepsilon.
	\end{split}
\end{equation}
Therefore, by unitarity and the triangle inequality, we have
\begin{equation}
	\begin{split}
		 \norm{f}_2
		&\leq\norm{\one_\Sigma\F f}_2+\norm{\one_{\Sigma^c}\F f}_2\\
		&\leq\norm{\one_\Sigma\F\one_{S}f}_2+\norm{\one_{\Sigma}\F\one_{S^c}f}_2+\norm{\one_{\Sigma^c}\F f}_2\\
		&\leq C_p\sqrt\varepsilon\norm{f}_2+\norm{\one_{S^c}f}_2
		+\norm{\one_{\Sigma^c}\F f}_2.
	\end{split}
\end{equation}
Choosing $\varepsilon$ small enough such that the first term on the right-hand side can be absorbed into the left-hand side and then squaring both sides, we obtain
\begin{equation}
	 \norm{f}_{2}^2\leq C_p\left(
	\norm{\one_{S^c}f}_{2}^2+
	\norm{\one_{\Sigma^c}\F f}_{2}^2\right),
\end{equation}
which is precisely \eqref{eq:uncertainty}. This completes the proof.
\end{proof}

\begin{remark}
When $p=1$, the two dyadic rates coincide and the argument recovers the thin-set principle of \cite{ZXD}. For $p\neq1$, formula~\eqref{eq:def_M_N} is the source of the reciprocal exponent. 
\end{remark}

\section{Time interval observability and exact controllability}\label{sec:timeinterval}
Following the approach of \cite{LBY}, in this section we use the uncertainty principle to establish observability over time intervals for the fractional Dunkl--Schr\"odinger equation and derive the corresponding exact controllability result. In Section~\ref{sec:resolvent}, we establish resolvent estimates. Section~\ref{sec:abstract} is devoted to deriving time-integrated observability estimates from stationary spectral estimates within an abstract framework. In Section~\ref{sec:mainproof}, we combine these results to establish the main observability theorem. Finally, in Section~\ref{sec:control}, we deduce exact controllability by duality.

\subsection{Thin spectral shells and resolvent estimates}\label{sec:resolvent}
We first verify that narrow annular spectral shells in frequency space are thin sets under the Dunkl measure.  

\begin{lemma}\label{lem:shell}
	Let $\beta>0$, $R_0\geq4$ and $0<\sigma\leq1$. The shell
	\[
	\mathcal A_{R_0,\sigma}
	=\{\xi\in\R^d:\big||\xi|-R_0\big|\leq\sigma R_0^{-\beta}\}
	\]
	is $(C_\beta\sigma,r_\beta;\mu_k)$-thin, with a constant independent of $R_0$ and $\sigma$.
\end{lemma}
\begin{proof}
	Fix $x$, put $r=r_\beta(x)$ and $\delta=\sigma R_0^{-\beta}$, and assume that the shell meets $B(x,r)$. Then there exists $\xi\in\mathcal A_{R_0,\sigma}\cap B(x,r)$ such that
	\begin{equation}
		\begin{split}
			\big||x|-R_0\big|
			&\leq\big||x|-|\xi|\big|+\big||\xi|-R_0\big|\\
			&\leq|x-\xi|+\big||\xi|-R_0\big|\\
			&\leq r+\delta\leq2,
		\end{split}
	\end{equation}
	which implies that $R_0-2\leq |x|\leq R_0+2$. Also, since $R_0\geq4$, we have $R_0/2\leq|x|\leq 3R_0/2$. Hence, $1+|x|\asymp R_0$. Consequently we have
	\begin{equation}
		\label{eq:spectral_shell_r_asymp}
		r=r_\beta(x)\asymp_\beta(1+|x|)^{-\beta}\asymp_\beta R_0^{-\beta}.
	\end{equation}
	The Euclidean intersection estimate is
	\begin{equation}\label{eq:shell_volume}
		|\mathcal A_{R_0,\sigma}\cap B(x,r)|\leq C_d\delta r^{d-1}.
	\end{equation}
	For $d\geq2$, the coarea formula reduces this to the fact that a sphere of radius at least $3$ has surface area at most $C_d r^{d-1}$ inside a ball of radius $r\leq1$. To see that fact, choose a point in the intersection: the intersection lies in a spherical cap of Euclidean radius $2r$, and the cap area is bounded by $C_d r^{d-1}$. For $d=1$, the shell consists of two intervals of length $2\delta$, and \eqref{eq:shell_volume} follows directly. Lemma~\ref{lem:lebesgue} now gives
	\begin{equation}
		\frac{\mu_k(\mathcal A_{R_0,\sigma}\cap B(x,r))}
		{\mu_k(B(x,r))}
		\leq C
		\frac{|\mathcal A_{R_0,\sigma}\cap B(x,r)|}{|B(x,r)|}
		\leq C\frac{\delta r^{d-1}}{r^d}
		= C\frac{\delta}{r}
		\leq C_\beta\sigma,
	\end{equation}
	where the last inequality uses \eqref{eq:spectral_shell_r_asymp} and $\delta=\sigma R_0^{-\beta}$. If the intersection is empty, the assertion is immediate. This also covers centers on reflection hyperplanes.
\end{proof}

Combining the preceding lemma with the uncertainty principle at complementary scales, we obtain the following high-energy resolvent estimate.
\begin{proposition}\label{prop:resolvent}
	Under the assumptions on $s,\alpha,A,\rho$ in
	Theorem~\ref{thm:main}, the density threshold $\gamma_*$
	can be chosen so that there exist constants $C,\lambda_0>0$
	such that
	\begin{equation}\label{eq:resolvent}
		\norm{f}_2^2\leq C\lambda^{-\theta}\norm{(A_s-\lambda)f}_2^2
		+C\norm{\one_\OO f}_2^2,
		\quad f\in\Dom(A_s),\quad\lambda\geq\lambda_0,
	\end{equation}
	where
	\begin{equation}\label{eq:theta}
		\theta=2-\frac1s-\frac1{\alpha s}\geq0.
	\end{equation}
	The constants are uniform over the class of observation sets in Theorem~\ref{thm:main}.
\end{proposition}
\begin{proof}
Set $S=\OO^c$. By Lemma~\ref{lem:scale}, $S$ is $(C(1-\gamma_*),r_\alpha;\mu_k)$-thin. First choose $\gamma_*$ sufficiently close to one that this thinness parameter is at most the threshold $\varepsilon_\alpha$ of Theorem~\ref{thm:uncertainty}. Next choose a fixed $\sigma\in(0,1]$ so that the thin shell $\mathcal A_{R_0,\sigma}$ in Lemma~\ref{lem:shell}, with $\beta=1/\alpha$, has thinness parameter at most $\varepsilon_\alpha$. This order of choices makes $\sigma$ independent of $\lambda$ and avoids a circular choice of thresholds.

Let $R_0=\lambda^{1/(2s)}\geq4$, let $\mathcal A=\mathcal A_{R_0,\sigma}$, and let $P=\F^{-1}\one_\mathcal A\F$. Since the transform of $Pf$ is supported in $\mathcal A$, applying Theorem~\ref{thm:uncertainty} with $\Sigma=\mathcal A$ we have
\begin{equation}\label{eq:shell_observation}
 \norm{Pf}_2^2\leq C\norm{\one_\OO Pf}_2^2.
\end{equation}
Put $\delta=\sigma R_0^{-1/\alpha}$. On the complement of the shell, we have
\begin{equation}\label{eq:spectral_gap}
 \big||\xi|^{2s}-R_0^{2s}\big|\geq c_sR_0^{2s-1}\delta,
\end{equation}
where $c_s$ is a constant depending on $s$. Indeed, since $r\mapsto r^{2s}$ is increasing, its smallest difference from $R_0^{2s}$ outside $(R_0-\delta,R_0+\delta)$ occurs at an endpoint. The mean value theorem and $R_0-\delta\geq R_0/2$ yield \eqref{eq:spectral_gap} at those endpoints.

By the definition of $P$ and Plancherel's identity we have
\begin{equation}
	\label{eq:norm_out_of_shell}
	\begin{split}
		\norm{(I-P)f}_2^2
		&=\norm{\mathcal{F}_k((I-P)f)}_2^2\\
		&=\norm{\one_{\mathcal{A}^{c}}\mathcal{F}_k(f)}_2^2.
	\end{split}
\end{equation}
Since $R_0=\lambda^{1/(2s)},$
it follows that $\lambda=R_0^{2s}.$
Therefore, \eqref{eq:spectral_gap} can be written as
\[
\big||\xi|^{2s}-\lambda\big|
\geq c_sR_0^{2s-1}\delta,
\quad \xi\in\mathcal A^c.
\]
It follows that
\[
1\leq
\frac{\big||\xi|^{2s}-\lambda\big|^2}
{c_s^2R_0^{4s-2}\delta^2},
\quad \xi\in\mathcal A^c.
\]
Consequently,
\[
|\mathcal F_k f(\xi)|^2
\leq
\frac{
	\big||\xi|^{2s}-\lambda\big|^2
	|\mathcal F_k f(\xi)|^2}
{c_s^2R_0^{4s-2}\delta^2}.
\]
Substituting the above inequality into \eqref{eq:norm_out_of_shell}, we have
\begin{equation}
	\label{eq:norm_estimate_out_of_shell}
	\begin{split}
		\norm{(I-P)f}_2^2
		&=\int_{\mathcal A^c}
		|\mathcal F_k f(\xi)|^2\dd\mu_k(\xi)\\
		&\leq
		\frac{1}{c_s^2R_0^{4s-2}\delta^2}
		\int_{\mathcal A^c}
		\big||\xi|^{2s}-\lambda\big|^2
		|\mathcal F_k f(\xi)|^2\dd\mu_k(\xi)\\
		&\leq
		\frac{1}{c_s^2R_0^{4s-2}\delta^2}
		\int_{\mathbb R^d}
		\big||\xi|^{2s}-\lambda\big|^2
		|\mathcal F_k f(\xi)|^2\dd\mu_k(\xi)\\
		&=\frac{1}{c_s^2R_0^{4s-2}\delta^2}
		\int_{\mathbb R^d}
		\left|\mathcal F_k((A_s-\lambda)f)(\xi)\right|^2\dd\mu_k(\xi)\\
		&=\frac{1}{c_s^2R_0^{4s-2}\delta^2}
		\norm{(A_s-\lambda)f}_2^2.
	\end{split}
\end{equation}
Since
\[\delta=\sigma R_0^{-1/\alpha},\]
it follows that
\[
	\frac{1}{c_s^2R_0^{4s-2}\delta^2}=c_s^{-2}\sigma^{-2}R_0^{-(4s-2-2/\alpha)}.
\]
Thus we have
\begin{equation}
	\label{eq:off_shell}
	\begin{split}
		\norm{(I-P)f}_2^2
		&\leq C\sigma^{-2}R_0^{-(4s-2-2/\alpha)}
		\norm{(A_s-\lambda)f}_2^2\\
		&= C\sigma^{-2}\left(\lambda^{1/(2s)}\right)^{-(4s-2-2/\alpha)}
		\norm{(A_s-\lambda)f}_2^2\\
		&=C'\lambda^{-\theta}\norm{(A_s-\lambda)f}_2^2,
	\end{split}
\end{equation}
where $C'=C\sigma^{-2}$ and $\theta=2-\frac1s-\frac1{\alpha s}$.

Finally, orthogonality, \eqref{eq:shell_observation}, and $\norm{\one_\OO}\leq1$ give
\[
	\begin{aligned}
		\norm{f}_2^2
		&=\norm{Pf}_2^2+\norm{(I-P)f}_2^2\\
		&\leq C\norm{\mathbf1_{\mathcal O}Pf}_2^2
		+\norm{(I-P)f}_2^2\\
		&=C\norm{\mathbf1_{\mathcal O}(f-(I-P)f)}_2^2
		+\norm{(I-P)f}_2^2\\
		&\leq2C\norm{\mathbf1_{\mathcal O}f}_2^2
		+(2C+1)\norm{(I-P)f}_2^2.
	\end{aligned}
\]
Substituting \eqref{eq:off_shell} into the above inequality and choosing the constant $C_1$ such that
\[
C_1\geq\max\{2C,(2C+1)C'\},
\]
we obtain
\[
\norm{f}_2^2
\leq C_1\norm{\mathbf{1}_{\mathcal O}f}_2^2
+C_1\lambda^{-\theta}
\norm{(A_s-\lambda)f}_2^2,
\]
which is precisely \eqref{eq:resolvent}. Every constant used in this argument is independent of the particular set $\OO$.
\end{proof}

\subsection{An abstract quantitative observability argument}\label{sec:abstract}
Let $\HH,\HH_1$ be complex Hilbert spaces, and let $B:\HH\to\HH_1$ be a bounded operator. We normalize $\norm{B}\leq1$ when this is convenient. We write $P_E=\one_{[0,E]}(H)$ for the spectral projection of a nonnegative self-adjoint operator $H$.

We first record the large-time argument with its time threshold.
\begin{lemma}\label{lem:constant_resolvent}
	Let $H$ be self-adjoint. Suppose that, for some $M,m>0$,
	the following resolvent estimate holds:
	\begin{equation}\label{eq:global_resolvent}
		\norm{f}^2\leq M\norm{(H-\lambda)f}^2+m\norm{Bf}^2,
		\quad f\in\Dom(H),\quad \lambda\in\R.
	\end{equation}
	Then, for every $T>\pi\sqrt M$ and every $f\in\mathcal H$,
	we have
	\begin{equation}\label{eq:large_time_abstract}
		\norm{f}^2\leq\frac{2mT}{T^2-M\pi^2}
		\int_0^T\norm{Be^{-itH}f}^2\dd t.
	\end{equation}
	Conversely, observability at some positive time implies
	a resolvent estimate of the form \eqref{eq:global_resolvent}.
\end{lemma}
\begin{proof}
	We first prove that the resolvent estimate \eqref{eq:global_resolvent} implies the observability estimate \eqref{eq:large_time_abstract}. Fix $T>\pi\sqrt M$ and
	$f\in\Dom(H)$, and define
	\[
	\chi(t)=
	\begin{cases}
		\sin(\pi t/T),&0\leq t\leq T,\\
		0,&t\notin[0,T],
	\end{cases}
	\qquad v(t)=\chi(t)e^{-itH}f.
	\]
	Since $\chi(0)=\chi(T)=0$, the zero extension belongs to
	$H^1(\R)$, and its weak derivative has no Dirac masses at the
	endpoints. By self-adjointness of $H$, the map
	$t\mapsto e^{-itH}f$ is continuous in the graph norm of $H$ and
	is continuously differentiable in $\HH$. Hence
	$v\in H^1(\R;\HH)\cap L^2(\R;\Dom(H))$ and
	\begin{equation}
		\label{eq:evolution_equation}
		(i\partial_t-H)v(t)=i\chi'(t)e^{-itH}f
	\end{equation}
	in $L^2(\R;\HH)$.
	
	We use the unitary time Fourier transform
	\[
	\mathcal{F}_t(v)(\lambda)=\frac{1}{\sqrt{2\pi}}
	\int_{\R}e^{it\lambda}v(t)\dd t.
	\]
	Since $v$ is compactly supported in time and integrable in the
	graph norm of $H$, we have $\widehat v(\lambda)\in\Dom(H)$
	for every $\lambda\in\R$, and $H$ commutes with the above integral.
	Taking the time Fourier transform of \eqref{eq:evolution_equation} therefore gives
	\begin{equation}
		(\lambda-H)\mathcal{F}_t(v)(\lambda)
		=i\mathcal{F}_t(\chi'e^{-itH}f)(\lambda).
	\end{equation}
	Applying \eqref{eq:global_resolvent} to $\mathcal{F}_t(v)(\lambda)$ at each $\lambda$ and
	integrating over $\lambda\in\R$ gives
	\begin{equation}
		\int_{\mathbb R}
		\norm{\mathcal{F}_t(v)(\lambda)}^2\dd\lambda
		\leq
		M\int_{\mathbb R}
		\norm{(H-\lambda)\mathcal{F}_t(v)(\lambda)}^2\dd\lambda
		+
		m\int_{\mathbb R}
		\norm{B\mathcal{F}_t(v)(\lambda)}^2\dd\lambda.
	\end{equation}
	Using Plancherel's theorem
	and the boundedness of $B$, we obtain
	\begin{equation}
		\begin{split}
			\int_{\R}\norm{v(t)}^2\dd t
			&\leq M\int_{\R}\norm{\chi'(t)e^{-itH}f}^2\dd t
			+m\int_{\R}\norm{Bv(t)}^2\dd t\\
			&=M\norm{f}^2\int_0^T|\chi'(t)|^2\dd t
			+m\int_0^T|\chi(t)|^2\norm{Be^{-itH}f}^2\dd t.
		\end{split}
	\end{equation}
	Here we have used the unitarity of $e^{-itH}$.
	Since $|\chi|\leq1$ and
	\[
	\int_0^T|\chi(t)|^2\dd t=\frac{T}{2},
	\qquad
	\int_0^T|\chi'(t)|^2\dd t=\frac{\pi^2}{2T},
	\]
	it follows that
	\begin{equation}
		\begin{split}
			\left(\frac{T}{2}-\frac{M\pi^2}{2T}\right)\norm{f}^2
			\leq m\int_0^T\norm{Be^{-itH}f}^2\dd t.
		\end{split}
	\end{equation}
	The coefficient on the left-hand side is positive because
	$T>\pi\sqrt M$. Dividing by it yields
	\eqref{eq:large_time_abstract}. Finally, $\Dom(H)$ is dense in
	$\HH$, and the map $f\mapsto Be^{-itH}f$ is bounded from
	$\HH$ to $L^2(0,T;\HH_1)$, with norm at most
	$\sqrt T\norm{B}$. Thus \eqref{eq:large_time_abstract}
	extends to every $f\in\HH$.
	
	Conversely, suppose that for some $T>0$ and $C_T>0$,
	\begin{equation}
		\label{eq:obsr_ineq}
		\norm{f}^2\leq C_T\int_0^T\norm{Be^{-itH}f}^2\dd t
		\quad(f\in\HH).
	\end{equation}
	Fix $f\in\Dom(H)$ and $\lambda\in\R$. By the spectral theorem
	and the inequality $|e^{-itx}-e^{-it\lambda}|\leq t|x-\lambda|$
	for $t\geq0$ and $x\in\R$, we have
	\begin{equation}
		\norm{e^{-itH}f-e^{-it\lambda}f}
		\leq t\norm{(H-\lambda)f}.
	\end{equation}
	Consequently, by the triangle inequality and
	$(a+b)^2\leq2a^2+2b^2$, we have
	\begin{equation}
		\norm{Be^{-itH}f}^2
		\leq 2\norm{Bf}^2+2t^2\norm{B}^2\norm{(H-\lambda)f}^2.
	\end{equation}
	Substituting this bound into \eqref{eq:obsr_ineq} and
	integrating in time gives
	\begin{equation}
		\norm{f}^2\leq 2C_T T\norm{Bf}^2
		+\frac{2C_T T^3\norm{B}^2}{3}\norm{(H-\lambda)f}^2.
	\end{equation}
	This proves \eqref{eq:global_resolvent}, with
	$m=2C_T T$ and any positive
	$M\geq 2C_T T^3\norm{B}^2/3$, independently of $\lambda$.
\end{proof}
 
The low energy hypothesis in the small-time argument is
\begin{equation}\label{eq:abstract_spectral}
 \norm{P_Ef}^2\leq K e^{K E^a}\norm{BP_Ef}^2,
 \qquad E\geq1,\quad f\in\HH,\quad 0<a<1.
\end{equation}
We provide a terminal-state heat observability estimate under the hypothesis \eqref{eq:abstract_spectral}. Here and below all constants in the abstract statements depend only on their displayed hypotheses.
\begin{lemma}\label{lem:heat}
Let $H\geq0$ be self-adjoint, let $\norm B\leq1$, and assume \eqref{eq:abstract_spectral} holds. With $q=a/(1-a)$, there is $C>0$ such that
\begin{equation}\label{eq:heat_obs}
 \norm{e^{-\tau H}z}^2\leq C e^{C\tau^{-q}}
 \int_0^\tau\norm{Be^{-tH}z}^2\dd t
 \qquad(0<\tau\leq1,\ z\in\HH).
\end{equation}
\end{lemma}
\begin{proof}
	Set $y(t)=e^{-tH}z$ for $t\geq0$. Since $H$ is
	nonnegative and self-adjoint, the semigroup is
	contractive and commutes with the spectral
	projection $P_E$. By orthogonality,
	\eqref{eq:abstract_spectral}, and $\norm B\leq1$,
	we have, for every $E\geq1$ and $v\in\HH$,
	\begin{equation}
		\label{eq:heat_low_energy_estimate}
		\begin{split}
			\norm v^2
			&=\norm{P_Ev}^2+\norm{(I-P_E)v}^2\\
			&\leq K e^{K E^a}\norm{BP_Ev}^2
			+\norm{(I-P_E)v}^2\\
			&\leq 2K e^{K E^a}\norm{Bv}^2
			+(2K e^{K E^a}+1)\norm{(I-P_E)v}^2,
		\end{split}
	\end{equation}
	where the last inequality follows from
	$BP_Ev=Bv-B(I-P_E)v$.
	
	Fix $b\geq0$ and $0<\ell\leq1$. Since $P_E$ commutes with the semigroup $e^{-tH}$, the semigroup property gives
	\begin{equation}
		(I-P_E)y(t)
		=e^{-(t-b)H}(I-P_E)y(b),
		\quad t\geq b.
	\end{equation}
	Since $I-P_E=\mathbf{1}_{(E,\infty)}(H)$,
	the spectral theorem gives
	\begin{equation}
		\norm{e^{-(t-b)H}(I-P_E)}_{\mathcal L(\HH)}
		\leq \sup_{\lambda>E}e^{-(t-b)\lambda}
		=e^{-E(t-b)}.
	\end{equation}
	Consequently, for $t\in[b+\ell/2,b+\ell]$,
	we obtain
	\begin{equation}
		\norm{(I-P_E)y(t)}^2
		\leq e^{-2E(t-b)}\norm{y(b)}^2
		\leq e^{-E\ell}\norm{y(b)}^2,
	\end{equation}
	where the last inequality follows from
	$t-b\geq\ell/2$.
	Applying \eqref{eq:heat_low_energy_estimate}
	to $v=y(t)$ and using $\norm{y(b+\ell)}\leq\norm{y(t)}$, we obtain
	\begin{equation}
		\begin{split}
			\norm{y(b+\ell)}^2
			&\leq 2K e^{K E^a}\norm{By(t)}^2
			+(2K e^{K E^a}+1)\norm{(I-P_E)y(t)}^2\\
			&\leq 2K e^{K E^a}\norm{By(t)}^2
			+(2K e^{K E^a}+1)e^{-E\ell}\norm{y(b)}^2.
		\end{split}
	\end{equation}
	Integrating over $[b+\ell/2,b+\ell]$
	and dividing by $\ell/2$ yields
	\begin{equation}
		\label{eq:heat_obsr_with_remain}
		\begin{split}
			\norm{y(b+\ell)}^2
			&\leq \frac{4K}{\ell}e^{K E^a}
			\int_{b+\ell/2}^{b+\ell}\norm{By(t)}^2\dd t
			+(2K e^{K E^a}+1)e^{-E\ell} \norm{y(b)}^2\\
			&\leq \frac{4K}{\ell}e^{K E^a}
			\int_b^{b+\ell}\norm{By(t)}^2\dd t
			+(2K e^{K E^a}+1)e^{-E\ell} \norm{y(b)}^2.
		\end{split}
	\end{equation}
	
	We may increase $K$ if necessary and assume that $K\geq1$. Take $E=(M/\ell)^{1/(1-a)}$ with $M\geq1$.
	Since $0<\ell\leq1$, this choice gives $E\geq1$, as required in the spectral estimate. Since we have assumed that $q=a/(1-a)$, we have
	\begin{equation}
		E^a=M^q\ell^{-q},\qquad
		E\ell=M^{q+1}\ell^{-q}.
	\end{equation}
	Set $x:=\ell^{-q}\geq1$. Then
	\begin{equation}
		E^a=M^qx,\qquad E\ell=M^{q+1}x.
	\end{equation}
	
	For the coefficient of the integral on the right-hand side of \eqref{eq:heat_obsr_with_remain}, taking logarithms
	and using
	\[
	\log\frac1\ell=\frac1q\log x\leq\frac{x}{q},
	\qquad \log(4K)\leq x\log(4K),
	\]
	we obtain
	\begin{equation}
		\begin{split}
			\log\left(\frac{4K}{\ell}e^{KE^a}\right)
			&=KM^qx+\log(4K)+\log\frac1\ell\\
			&\leq\left(KM^q+\log(4K)+\frac1q\right)x.
		\end{split}
	\end{equation}
	Thus
	\begin{equation}
		\label{eq:esti_coeffi_integr}
		\frac{4K}{\ell}e^{KE^a}\leq e^{A\ell^{-q}},
		\quad\text{where}\quad
		A=KM^q+\log(4K)+\frac1q.
	\end{equation}
	
	For the coefficient of the remainder on the right-hand side of \eqref{eq:heat_obsr_with_remain}, since $x=\ell^{-q}\geq1$ and
	$e^{KM^qx}\geq1$, we have
	\begin{equation}
		2K e^{K E^a}+1=2Ke^{KM^qx}+1\leq(2K+1)e^{KM^qx}.
	\end{equation}
	Consequently,
	\begin{equation}
		\label{eq:esti_coeffi_remain}
		\begin{split}
			(2Ke^{KE^a}+1)e^{-E\ell}
			&\leq(2K+1)e^{-(M^{q+1}-KM^q)x}\\
			&=e^{-(M^{q+1}-KM^q)x+\log(2K+1)}\\
			&\leq e^{-(M^{q+1}-KM^q-\log(2K+1))x},
		\end{split}
	\end{equation}
	where the last inequality follows from $x\geq1$. Hence, setting
	\begin{equation}
		D=M^{q+1}-KM^q-\log(2K+1)
	\end{equation}
	and combining \eqref{eq:heat_obsr_with_remain}, \eqref{eq:esti_coeffi_integr} and \eqref{eq:esti_coeffi_remain},
	we obtain
	\begin{equation}\label{eq:heat_iteration}
		\norm{y(b+\ell)}^2
		\leq e^{A\ell^{-q}}
		\int_b^{b+\ell}\norm{By(t)}^2\dd t
		+e^{-D\ell^{-q}}\norm{y(b)}^2.
	\end{equation}
	
	As $M\to\infty$,
	\begin{equation}
		A=KM^q+O_{K,a}(1),\qquad
		D=M^{q+1}-KM^q+O_K(1).
	\end{equation}
	It follows that
	\[
	\frac{D}{A}\sim\frac{M}{K}\longrightarrow+\infty.
	\]
	We may therefore choose $M$, depending only on $K$ and $a$, so large that
	\begin{equation}
		\label{eq:def_D}
		D\geq A(2^q-1)>0.
	\end{equation}
	Fix this choice of $M$ from now on. Thus $A$ and $D$ depend only
	on $K$ and $a$.
	
	We now iterate \eqref{eq:heat_iteration}. Fix $0<\tau\leq1$ and set
	\[
	t_j=2^{-j}\tau,\qquad
	\ell_j=t_j-t_{j+1}=\frac{t_j}{2},\qquad j\geq0.
	\]
	Then $\ell_j\leq1$ and $\ell_j^{-q}=2^qt_j^{-q}$.
	Applying \eqref{eq:heat_iteration} with $b=t_{j+1}$ and
	$\ell=\ell_j$, we get
	\begin{equation}
		\label{eq:heat_iteration_2}
		\norm{y(t_j)}^2
		\leq e^{2^qAt_j^{-q}}
		\int_{t_{j+1}}^{t_j}\norm{By(t)}^2\dd t
		+e^{-2^qDt_j^{-q}}\norm{y(t_{j+1})}^2.
	\end{equation}
	Set $L:=2^qA$. Multiplying \eqref{eq:heat_iteration_2} by
	$e^{-Lt_j^{-q}}$ gives
	\begin{equation}
		\label{eq:heat_iteration_3}
		e^{-Lt_j^{-q}}\norm{y(t_j)}^2
		\leq \int_{t_{j+1}}^{t_j}\norm{By(t)}^2\dd t
		+e^{-(L+2^qD)t_j^{-q}}\norm{y(t_{j+1})}^2.
	\end{equation}
	By \eqref{eq:def_D} we have
	\[
	\begin{aligned}
		L+2^qD
		&\geq2^qA+2^qA(2^q-1)\\
		&=2^{2q}A=2^qL.
	\end{aligned}
	\]
	Since $t_{j+1}^{-q}=2^qt_j^{-q}$, we have
	\[
	e^{-(L+2^qD)t_j^{-q}}
	\leq e^{-2^qLt_j^{-q}}
	=e^{-Lt_{j+1}^{-q}}.
	\]
	Therefore \eqref{eq:heat_iteration_3} yields
	\begin{equation}
		e^{-Lt_j^{-q}}\norm{y(t_j)}^2
		-e^{-Lt_{j+1}^{-q}}\norm{y(t_{j+1})}^2
		\leq
		\int_{t_{j+1}}^{t_j}\norm{By(t)}^2\dd t.
	\end{equation}
	Summing for $j=0,\ldots,n$, all intermediate terms on the left
	cancel. Since $t_0=\tau$, this gives
	\begin{equation}
		\label{eq:heat_iteration_4}
		e^{-L\tau^{-q}}\norm{y(\tau)}^2
		\leq
		\int_{t_{n+1}}^\tau\norm{By(t)}^2\dd t
		+e^{-Lt_{n+1}^{-q}}\norm{y(t_{n+1})}^2.
	\end{equation}
	The semigroup is contractive, so $\norm{y(t)}\leq\norm{z}$.
	As $t_{n+1}\downarrow0$ and $L,q>0$, we have
	\begin{equation}
		\label{eq:heat_remain_to_0}
		e^{-Lt_{n+1}^{-q}}\norm{y(t_{n+1})}^2
		\leq e^{-Lt_{n+1}^{-q}}\norm{z}^2\longrightarrow0.
	\end{equation}
	Moreover, $\norm{By(t)}^2\leq\norm{z}^2$, since $\norm{B}\leq1$
	and the semigroup is contractive. Hence the integrand is bounded
	and nonnegative, and
	\begin{equation}
		\label{eq:heat_integr_limit}
		\int_{t_{n+1}}^\tau\norm{By(t)}^2\dd t
		\longrightarrow
		\int_0^\tau\norm{By(t)}^2\dd t.
	\end{equation}
	Letting $n\to\infty$ and using $y(\tau)=e^{-\tau H}z$, we obtain from \eqref{eq:heat_iteration_4}, \eqref{eq:heat_remain_to_0} and \eqref{eq:heat_integr_limit} that
	\begin{equation}
		\norm{e^{-\tau H}z}^2
		\leq e^{L\tau^{-q}}
		\int_0^\tau\norm{Be^{-tH}z}^2\dd t.
	\end{equation}
	Finally, since $\tau^{-q}\geq1$, the choice $C=\max\{1,L\}$
	implies $e^{L\tau^{-q}}\leq C e^{C\tau^{-q}}$.
	This proves \eqref{eq:heat_obs}.
\end{proof}

\begin{remark}
	The norm on the left of \eqref{eq:heat_obs} is the terminal-state norm. Replacing it by $\norm z$ for arbitrary $z$ would destroy the estimate even for full observation, because heat solutions with arbitrarily high spectral support decay on arbitrarily short time scales.
\end{remark}
 
We next assume a decaying high-energy resolvent estimate:
\begin{equation}\label{eq:abstract_highres}
 \norm{f}^2\leq C_0\lambda^{-\theta}\norm{(H-\lambda)f}^2
 +C_0\norm{Bf}^2,
 \quad f\in\Dom(H),\quad\lambda\geq\lambda_0,
 \quad 0<\theta<2.
\end{equation}
Now we establish a high-energy observability estimate under the hypothesis \eqref{eq:abstract_highres}.
\begin{lemma}\label{lem:high_obs}
Suppose $H\geq0$ and \eqref{eq:abstract_highres} holds. There exist constants $K_0,C_1,C_2,C_3>0$ such that, for $0<T\leq1$, $E\geq K_0T^{-2/\theta}$, and every $f\in\mathcal{H}$, we have
\begin{align}
 \norm{(I-P_E)f}^2
 &\leq\frac{C_1}{T}\int_0^T
 \norm{Be^{-itH}(I-P_E)f}^2\dd t,\label{eq:high_obs}\\
 \norm f^2
 &\leq\frac{C_2}{T}\int_0^T\norm{Be^{-itH}f}^2\dd t
 +C_3\norm{P_Ef}^2.\label{eq:weak_obs}
\end{align}
\end{lemma}
\begin{proof}
	We first establish \eqref{eq:high_obs} for
	$f\in\Dom(H)$. Set
	\[
	g=(I-P_E)f.
	\]
	Choose a nonzero function
	$\chi\in C_c^\infty(0,1)$, and write $\chi_T(t)=\chi(t/T)$. Set
	\[
	v(t)=\chi_T(t)e^{-itH}g,\quad t\in\mathbb R,
	\]
	where $v$ is extended by zero outside $(0,T)$.
	Since $\chi$ is compactly supported in $(0,1)$,
	this extension creates no endpoint terms. Moreover,
	$g\in\operatorname{Dom}(H)$, so
	$v\in H^1(\mathbb R;\mathcal H)$.
	
	We again use the unitary time Fourier transform as in Lemma~\ref{lem:constant_resolvent}:
	\[
	\mathcal{F}_t(v)(\lambda)
	=\frac{1}{\sqrt{2\pi}}
	\int_{\mathbb R}e^{it\lambda}v(t)\dd t.
	\]
	The spectral theorem gives
	\begin{equation}
		\mathcal{F}_t(v)(\lambda)
		=\varphi_{T,\lambda}(H)g, \quad \text{where} \quad
		\varphi_{T,\lambda}(\mu)
		=\frac{1}{\sqrt{2\pi}}
		\int_0^T e^{it(\lambda-\mu)}
		\chi(t/T)\dd t.
	\end{equation}
	For fixed $T$ and $\lambda$, the function $\varphi_{T,\lambda}$ is bounded. Hence
	$\varphi_{T,\lambda}(H)$ preserves the spectral
	subspace $\mathbf 1_{(E,\infty)}(H)\mathcal H$;
	it also preserves $\operatorname{Dom}(H)$,
	since it commutes with $H$. Therefore
	\[
	\mathcal{F}_t(v)(\lambda)\in
	\mathbf 1_{(E,\infty)}(H)\mathcal H
	\cap\operatorname{Dom}(H).
	\]
	In particular, the spectral support of
	$\mathcal{F}_t(v)(\lambda)$ is contained in $(E,\infty)$.
	
	We now estimate $\mathcal{F}_t(v)(\lambda)$ in two regions.
	If $\lambda\geq E/2\geq\lambda_0$, the resolvent
	estimate \eqref{eq:abstract_highres}, applied to
	$\mathcal{F}_t(v)(\lambda)$, gives
	\begin{equation}
		\begin{split}
			\norm{\mathcal{F}_t(v)(\lambda)}^2
			&\leq C_0\lambda^{-\theta}
			\norm{(H-\lambda)\mathcal{F}_t(v)(\lambda)}^2
			+C_0\norm{B\mathcal{F}_t(v)(\lambda)}^2\\
			&\leq CE^{-\theta}
			\norm{(H-\lambda)\mathcal{F}_t(v)(\lambda)}^2
			+C\norm{B\mathcal{F}_t(v)(\lambda)}^2.
		\end{split}
	\end{equation}
	Here and below, $C$ denotes a constant independent
	of $E,T,f$.
	On the other hand, if $\lambda<E/2$, the spectral
	support just established implies
	\begin{equation}
		\norm{(H-\lambda)\mathcal{F}_t(v)(\lambda)}
		\geq (E-\lambda)\norm{\mathcal{F}_t(v)(\lambda)}
		\geq \frac E2\norm{\mathcal{F}_t(v)(\lambda)}.
	\end{equation}
	Consequently,
	\begin{equation}
		\norm{\mathcal{F}_t(v)(\lambda)}^2
		\leq 4E^{-2}
		\norm{(H-\lambda)\mathcal{F}_t(v)(\lambda)}^2.
	\end{equation}
	Combining these two estimates and integrating over $\lambda\in\R$, we obtain
	\begin{equation}
		\label{eq:Fourier_resol_esti}
		\begin{split}
			\int_{\mathbb R}\norm{\mathcal{F}_t(v)(\lambda)}^2\dd\lambda
			&\leq C(E^{-\theta}+E^{-2})
			\int_{\mathbb R}
			\norm{(H-\lambda)\mathcal{F}_t(v)(\lambda)}^2\dd\lambda\\
			&\qquad+C\int_{\mathbb R}
			\norm{B\mathcal{F}_t(v)(\lambda)}^2\dd\lambda.
		\end{split}
	\end{equation}
	
	Since
	\begin{equation}
		(H-\lambda)\mathcal{F}_t(v)(\lambda)
		=-i\mathcal{F}_t(\chi_T'(t)e^{-itH}g)(\lambda),
		\qquad
		\chi_T'(t)=T^{-1}\chi'(t/T),
	\end{equation}
	and $e^{-itH}$ is unitary, by Plancherel's theorem we have
	\begin{equation}
		\int_{\mathbb R}\norm{\mathcal{F}_t(v)(\lambda)}^2\dd\lambda
		=\int_{\mathbb R}\norm{v(t)}^2\dd t
		=T\norm{\chi}_{L^2(0,1)}^2\norm{g}^2,
	\end{equation}
	\begin{equation}
		\int_{\mathbb R}
		\norm{(H-\lambda)\mathcal{F}_t(v)(\lambda)}^2\dd\lambda
		=\int_{\mathbb R}
		\norm{\chi_T'(t)e^{-itH}g}^2\dd t
		=T^{-1}\norm{\chi'}_{L^2(0,1)}^2\norm{g}^2,
	\end{equation}
	and
	\begin{equation}
		\begin{split}
			\int_{\mathbb R}\norm{B\mathcal{F}_t(v)(\lambda)}^2\dd\lambda
			&=\int_0^T
			|\chi(t/T)|^2\norm{Be^{-itH}g}^2\dd t\\
			&\leq \norm{\chi}_{L^\infty(0,1)}^2
			\int_0^T\norm{Be^{-itH}g}^2\dd t.
		\end{split}
	\end{equation}
	Substitution into \eqref{eq:Fourier_resol_esti} yields
	\begin{equation}
		\label{eq:high_energy_obsr_with_remain}
		\begin{split}
			T\norm{\chi}_{L^2(0,1)}^2\norm{g}^2
			&\leq C(E^{-\theta}+E^{-2})T^{-1}
			\norm{\chi'}_{L^2(0,1)}^2\norm{g}^2\\
			&\qquad+C\norm{\chi}_{L^\infty(0,1)}^2
			\int_0^T\norm{Be^{-itH}g}^2\dd t.
		\end{split}
	\end{equation}
	
	It remains to absorb the first term on the right.
	If $E\geq K_0T^{-2/\theta}$, then, since
	$0<T\leq1$ and $0<\theta<2$, we have
	\[
	E^{-\theta}T^{-2}\leq K_0^{-\theta},
	\]
	and
	\[
	E^{-2}T^{-2}
	\leq K_0^{-2}T^{4/\theta-2}
	\leq K_0^{-2}.
	\]
	Choose $K_0$ sufficiently large so that
	\begin{equation}
		C(E^{-\theta}+E^{-2})T^{-2}
		\norm{\chi'}_{L^2(0,1)}^2
		\leq \frac12\norm{\chi}_{L^2(0,1)}^2,
	\end{equation}
	and increase $K_0$, so that
	$E/2\geq\lambda_0$.
	The first term on the right-hand side of \eqref{eq:high_energy_obsr_with_remain} can then be absorbed into the left-hand side. Thus we obtain
	\begin{equation}
		\norm{g}^2
		\leq \frac{C_1}{T}
		\int_0^T\norm{Be^{-itH}g}^2\dd t,
	\end{equation}
	which is \eqref{eq:high_obs} for $f\in\operatorname{Dom}(H)$.
	
	For a general $f\in\mathcal H$, let
	\[
	f_n=\mathbf 1_{[0,n]}(H)f.
	\]
	Then $f_n\in\operatorname{Dom}(H)$ and
	$f_n\to f$ in $\mathcal H$.
	Since $B$ is bounded and $e^{-itH}$ is unitary,
	the corresponding observation functions converge
	in $L^2(0,T;\mathcal H_1)$.
	Passing to the limit proves \eqref{eq:high_obs} for every
	$f\in\mathcal H$.
	
	Finally, decompose
	\[
	f=(I-P_E)f+P_Ef.
	\]
	By the triangle inequality and
	$\norm{Be^{-itH}P_Ef}\leq\norm{B}\norm{P_Ef}$,
	we have
	\begin{equation}
		\int_0^T
		\norm{Be^{-itH}(I-P_E)f}^2\dd t
		\leq
		2\int_0^T\norm{Be^{-itH}f}^2\dd t
		+2T\norm{B}^2\norm{P_Ef}^2.
	\end{equation}
	Applying \eqref{eq:high_obs} and using the orthogonality
	of the spectral decomposition, we conclude that
	\begin{equation}
		\begin{split}
			\norm{f}^2
			&=\norm{(I-P_E)f}^2+\norm{P_Ef}^2\\
			&\leq \frac{C_1}{T}\int_0^T
			\norm{Be^{-itH}(I-P_E)f}^2\dd t
			+\norm{P_Ef}^2\\
			&\leq \frac{2C_1}{T}
			\int_0^T\norm{Be^{-itH}f}^2\dd t
			+(2C_1\norm{B}^2+1)\norm{P_Ef}^2.
		\end{split}
	\end{equation}
	This is \eqref{eq:weak_obs}, with
	\[
	C_2=2C_1,\qquad
	C_3=2C_1\norm{B}^2+1.
	\]
	The proof is complete.
\end{proof}

In particular, the absorption condition is $E^{-\theta}T^{-2}\ll1$. This is where the resolvent decay rate enters the proof. For $H=-\Delta_k+1$ and a transform radius $N\asymp\sqrt E$, this argument requires $N\gtrsim T^{-1/\theta}$, rather than a cutoff independent of $\theta$.

Combining the high-energy observability estimate with a Gaussian argument to control the low-energy spectral component, we establish an abstract observability inequality with an explicit bound on the observability cost in terms of the observation time.
\begin{theorem}\label{thm:abstract}
Let $H\geq0$ be self-adjoint and $\norm B\leq1$. Suppose \eqref{eq:abstract_spectral} and \eqref{eq:abstract_highres} hold with
\begin{equation}\label{eq:abstract_range}
 0<a<1,\qquad 0<\theta\leq2(1-a).
\end{equation}
There is $C>0$ such that
\begin{equation}
	\label{eq:abstract_obs}
	\norm f^2\leq C\exp(C T^{-2a/\theta})
	\int_0^T\norm{Be^{-itH}f}^2\dd t
	\qquad(T>0,\ f\in\HH).
\end{equation}
The same assertion holds with $e^{itH}$ in place of $e^{-itH}$.
\end{theorem}
\begin{proof}
	Fix $f\in\mathcal H$ and $0<T\le 1$. Set
	\begin{equation}
		J=\int_0^T \norm{Be^{-itH}f}^{2}\,\mathrm{d}t,\qquad
		t_0=\frac{T}{2}.
	\end{equation}
	Recall that $P_E=\mathbf{1}_{[0,E]}(H)$. By Lemma~\ref{lem:high_obs}, for every
	$E\ge K_0T^{-2/\theta}$, we have
	\begin{equation}
		\label{eq:thm54-reduction}
		\norm{f}^{2}\le C_2T^{-1}J+C_3\norm{P_E f}^{2}.
	\end{equation}
	We use heat observability to bound $\norm{P_E f}^{2}$ by an observation term and a multiple of $\norm{f}^2$ that can be absorbed in \eqref{eq:thm54-reduction}.
	
	\medskip
	\noindent\emph{Step 1: Gaussian representation and heat observability.}
	For $h>0$ and $r\geq 0$, define
	\begin{equation}\label{eq:thm54-gaussian}
		G_{h,r}(t)=\frac{1}{\sqrt{2\pi h}}e^{-(t-t_0-ir)^2/(2h)},\qquad
		W(r)=\int_{\mathbb R}G_{h,r}(t)e^{-itH}f\dd t.
	\end{equation}
	The modulus of the kernel is
	\begin{equation}
		\label{eq:thm54-modulus}
		|G_{h,r}(t)|=\frac{1}{\sqrt{2\pi h}}e^{r^2/(2h)}e^{-(t-t_0)^2/(2h)}.
	\end{equation}
	Since $\norm{e^{-itH}f}=\norm{f}$, the integral in
	\eqref{eq:thm54-gaussian} is an absolutely convergent Bochner integral
	in $\mathcal H$. With $v=t-t_0$, the Fourier transform of the real
	Gaussian at frequency $\lambda-r/h$ gives
	\begin{equation}
		\begin{aligned}
			\int_{\mathbb R}G_{h,r}(t)e^{-it\lambda}\dd t
			&= \frac{e^{-it_0\lambda+r^2/(2h)}}{\sqrt{2\pi h}}
			\int_{\mathbb R}e^{-v^2/(2h)}e^{-iv(\lambda-r/h)}\dd v\\
			&= e^{-it_0\lambda}\exp\!\left(
			\frac{r^2}{2h}-\frac{h}{2}\left(\lambda-\frac{r}{h}\right)^2\right)\\
			&= e^{-it_0\lambda}e^{r\lambda-h\lambda^2/2}.
		\end{aligned}
	\end{equation}
	In particular, the last two equalities show that $r\lambda-h\lambda^2/2\leq r^2/(2h)$, so
	$e^{rH-hH^2/2}$ is a bounded spectral multiplier on $\mathcal H$. The spectral theorem and the integrable bound
	\eqref{eq:thm54-modulus} yield
	\begin{equation}
		\label{eq:thm54-multiplier}
		W(r)=e^{-it_0H}e^{rH-hH^2/2}f.
	\end{equation}
	
	Fix $0<\tau\leq 1$. Multiplying the spectral multiplier of $W(\tau)$ in
	\eqref{eq:thm54-multiplier} by $e^{-s\lambda}$ yields the heat evolution identity
	\begin{equation}
		e^{-sH}W(\tau)=W(\tau-s)\quad(0\leq s\leq\tau),\qquad
		\norm{W(0)}=\norm{e^{-hH^2/2}f}.
	\end{equation}
	Thus $W(0)$ is the terminal state of the heat evolution starting from
	$W(\tau)$. Applying Lemma~\ref{lem:heat} to $z=W(\tau)$ and changing the heat time variable $s$ to $r=\tau-s$ in the observation integral, we obtain
	\begin{equation}\label{eq:thm54-heat}
		\norm{e^{-hH^2/2}f}^{2}
		\leq C_{\mathrm h} e^{C_{\mathrm h}\tau^{-q}}
		\int_0^\tau \norm{BW(r)}^{2}\dd r,\qquad
		q=\frac{a}{1-a}.
	\end{equation}
	
	\medskip
	\noindent\emph{Step 2: observation on $[0,T]$ and the Gaussian tails.}
	Write $W(r)=W_{\mathrm{in}}(r)+W_{\mathrm{out}}(r)$, where the two vectors are the integrals in \eqref{eq:thm54-gaussian} over $[0,T]$ and
	its complement, respectively. Since $B$ is bounded, we can apply it inside each integral. By Cauchy--Schwarz in $t$ and
	\eqref{eq:thm54-modulus} we have
	\begin{equation}
		\label{eq:esti_BW_in}
		\norm{BW_{\mathrm{in}}(r)}^{2}
		\leq J\int_0^T|G_{h,r}(t)|^{2}\dd t
		\leq \frac{e^{r^2/h}}{2\sqrt{\pi h}}J.
	\end{equation}
	The last bound follows by extending the integral to $\R$ and using the classical Gaussian integral. For $t\notin[0,T]$, the choice of $t_0$ gives $|v|=|t-t_0|\geq T/2$. Hence we have $v^2/(2h)\geq v^2/(4h)+T^2/(16h)$.
	Since $\norm{Be^{-itH}f}\leq\norm{f}$, combining with \eqref{eq:thm54-modulus} we have
	\begin{equation}
		\label{eq:esti_BW_out}
		\begin{split}
			\norm{BW_{\mathrm{out}}(r)}^{2}
			&\leq \norm{f}^2
			\left(\int_{\R\setminus[0,T]} |G_{h,r}(t)| \dd t \right)^2\\
			&\leq \frac{e^{r^2/h}}{2\pi h}\norm{f}^2
			\left(\int_{|v|\geq T/2} e^{-v^2/(2h)} \dd v \right)^2\\
			&\leq \frac{e^{r^2/h}}{2\pi h}\norm{f}^2
			\left(\int_{|v|\geq T/2} e^{-v^2/(4h)-T^2/(16h)} \dd v \right)^2\\
			&\leq \frac{e^{r^2/h-T^2/(8h)}}{2\pi h}\norm{f}^2
			\left(\int_{\R} e^{-v^2/(4h)} \dd v \right)^2\\
			&=2e^{r^2/h-T^2/(8h)}\norm{f}^2.
		\end{split}
	\end{equation}
	Using $\norm{x+y}^{2}\leq 2\norm{x}^{2}+2\norm{y}^{2}$ and
	$r^2\leq\tau^2$ in \eqref{eq:thm54-heat} together with \eqref{eq:esti_BW_in} and \eqref{eq:esti_BW_out}, we have
	\begin{equation}
		\label{eq:thm54-gaussian-estimate}
		\begin{split}
			\norm{e^{-hH^2/2}f}^{2}
			&\leq 2C_{\mathrm h} e^{C_{\mathrm h}\tau^{-q}}
			\int_0^\tau \left(\norm{BW_{\mathrm{in}}(r)}^{2}+\norm{BW_{\mathrm{out}}(r)}^2\right)\dd r\\
			&\leq C\tau h^{-1/2}\exp\!\left(
			C_{\mathrm h}\tau^{-q}+\frac{\tau^2}{h}\right)J
			+C\tau\exp\!\left(C_{\mathrm h}\tau^{-q}+\frac{\tau^2}{h}-\frac{T^2}{8h}\right)
			\norm{f}^{2}.
		\end{split}
	\end{equation}
	
	\medskip
	\noindent\emph{Step 3: recovering the low-energy component.}
	On the spectral interval $[0,E]$, we have $e^{-h\lambda^2}\geq e^{-hE^2}$. Since $P_E$ commutes with $e^{-hH^2/2}$, orthogonality and the spectral theorem give
	\begin{equation}
		\norm{e^{-hH^2/2}f}^{2}
		\geq \norm{e^{-hH^2/2}P_E f}^{2}
		\geq e^{-hE^2}\norm{P_E f}^{2}.
	\end{equation}
	Thus by \eqref{eq:thm54-gaussian-estimate} we have
	\begin{equation}
		\begin{split}
			\norm{P_E f}^{2}
			&\leq e^{hE^2}\norm{e^{-hH^2/2}f}^{2}\\
			&\leq C\tau h^{-1/2}\exp\!\left(hE^2+
			C_{\mathrm h}\tau^{-q}+\frac{\tau^2}{h}\right)J\\
			&\quad+C\tau\exp\!\left(hE^2+C_{\mathrm h}\tau^{-q}+\frac{\tau^2}{h}-\frac{T^2}{8h}\right)
			\norm{f}^{2}.
		\end{split}
	\end{equation}
	To balance the three positive contributions in the exponent, take
	\begin{equation}
		h=E^{-(2-a)},\qquad \tau=E^{-(1-a)},\qquad E\geq1.
	\end{equation}
	With these choices, we have
	\begin{equation}
		hE^2=\tau^{-q}=\tau^2/h=E^a,\qquad \tau h^{-1/2}=E^{a/2},\qquad 0<\tau\leq1.
	\end{equation}
	Consequently, with $C_4=C_{\mathrm h}+2$
	and some $C_5>0$, we have
	\begin{equation}
		\label{eq:thm54-low-energy}
		\norm{P_E f}^{2}
		\leq C_5 E^{a/2}e^{C_4E^a}J
		+C_5\tau\exp\!\left(C_4E^a-\frac{T^2E^{2-a}}{8}\right)\norm{f}^{2}.
	\end{equation}
	
	\medskip
	\noindent\emph{Step 4: uniform absorption and the time cost.}
	Set $E=KT^{-2/\theta}$ with $K\ge\max\{1,K_0\}$, where $K_0$ is introduced in Lemma~\ref{lem:high_obs}. Since we have assumed that $0<\theta\leq 2(1-a)$ and $0<T\leq 1$, it follows that
	\begin{equation}
		T^2E^{2-2a}=K^{2-2a}T^{2-4(1-a)/\theta}\geq K^{2-2a}.
	\end{equation}
	Therefore the exponent in the remainder of \eqref{eq:thm54-low-energy}
	is at most $(C_4-K^{2-2a}/8)E^a$. Choose $K$ large enough such that
	$K^{2-2a}/8\geq C_4+1$ and $C_3C_5 e^{-K^a}\leq 1/2$. Since $E\geq K\geq 1$
	and $\tau\leq 1$, the remainder in \eqref{eq:thm54-low-energy},
	multiplied by $C_3$, is at most $\frac12\norm{f}^{2}$ uniformly for
	$0<T\leq 1$. Substituting \eqref{eq:thm54-low-energy} into
	\eqref{eq:thm54-reduction} and absorbing this term yields
	\begin{equation}
		\norm{f}^{2}\leq 2\left(C_2T^{-1}+C_3C_5E^{a/2}e^{C_4E^a}\right)J.
	\end{equation}
	Here $E^a=K^a T^{-2a/\theta}$ and $E^{a/2}=K^{a/2}T^{-a/\theta}$.
	Since $\log(1/T)\leq(\theta/(2a))T^{-2a/\theta}$ for $0<T\leq 1$,
	the factors $T^{-1}$ and $E^{a/2}$ can both be absorbed into an exponential of order $T^{-2a/\theta}$. This proves \eqref{eq:abstract_obs} for $0<T\leq 1$.
	For $T\geq 1$, apply the estimate at $T=1$ and use monotonicity of
	the observation integral. Enlarging the constant $C$ gives
	\eqref{eq:abstract_obs} for all $T>0$.
	
	Finally, set $g=e^{iTH}f$. The change of variables $s=T-t$ gives
	\begin{equation}
		\int_0^T \norm{Be^{itH}f}^{2}\dd t
		= \int_0^T \norm{Be^{-isH}g}^{2}\dd s,\qquad
		\norm{g}=\norm{f}.
	\end{equation}
	Applying \eqref{eq:abstract_obs} to $g$ proves the assertion for $e^{itH}$.
\end{proof}

\begin{remark}\label{rem:abstract_scope}
The proof includes the endpoint $\theta=2(1-a)$. If instead $2(1-a)<\theta<2$, the same argument works with $E=K\max(T^{-2/\theta},T^{-1/(1-a)})$ and gives the exponent $\max(2a/\theta,a/(1-a))$. Only the range in Theorem~\ref{thm:abstract} is needed for the applications below. In either case, a quantitative conclusion uses the rate of decay in the resolvent estimate, rather than only the fact that its coefficient tends to zero.
\end{remark}

\subsection{Proof of the time interval theorem}\label{sec:mainproof}

Combining the resolvent estimate established in Section~\ref{sec:resolvent}
with the abstract observability results of Section~\ref{sec:abstract},
we now prove Theorem~\ref{thm:main}.
\begin{proof}[Proof of Theorem~\ref{thm:main}]
Take $B=\one_\OO$ on $L_k^2$. Choose $\gamma_*$ close enough to one that both Proposition~\ref{prop:resolvent} applies and Lemma~\ref{lem:scale} makes $\OO$ $(1/2,1;\mu_k)$-thick. This choice depends only on the parameters in the theorem. Proposition~\ref{prop:LS} is then available with a uniform constant.

\medskip\noindent\emph{The critical case.}
If $\alpha=(2s-1)^{-1}$, then $\theta=0$ in \eqref{eq:resolvent}. The coefficient of the residual is uniformly bounded for $\lambda\geq\lambda_0$. We extend that estimate to all real $\lambda$.

Fix $E_0>\lambda_0+1$ and set $P=\one_{[0,E_0]}(A_s)$. Then for $\lambda<\lambda_0$, we have $E-\lambda>E_0-\lambda>1$ for all $E>E_0$. Thus, by the spectral theorem we have
\begin{equation}
	\label{eq:critical_high_frequency}
	\begin{split}
		\norm{(I-P)f}_2^2
		&\leq \norm{(A_s-\lambda)(I-P)f}_2^2\\
		&=\norm{(I-P)(A_s-\lambda)f}_2^2\\
		&\leq \norm{(A_s-\lambda)f}_2^2,
	\end{split}
\end{equation}
where we have used the fact that $P$ commutes with $A_s$ and that $I-P$ is an orthogonal projection.
Since $A_s$ is the Dunkl multiplier with symbol $|\xi|^{2s}$, it follows that the transform support of $Pf$ lies in $\overline{B(0,E_0^{1/(2s)})}$.
Applying Proposition~\ref{prop:LS} with $N=E_0^{1/(2s)}$ then gives a constant $K_1=K\exp(KE_0^{1/(2s)})$, independent of $f$ and of the particular observation set, such that
\begin{equation}
	\label{eq:critical_low_frequency}
	\begin{split}
		\norm{Pf}_2^2
		&\leq K_1\norm{BPf}_2^2\\
		&=K_1\norm{Bf-B(I-P)f}_2^2\\
		&\leq 2K_1\norm{Bf}_2^2
		+2K_1\norm{B(I-P)f}_2^2\\
		&\leq 2K_1\norm{Bf}_2^2
		+2K_1\norm{(I-P)f}_2^2.
	\end{split}
\end{equation}
Combining \eqref{eq:critical_high_frequency} and \eqref{eq:critical_low_frequency} and using the orthogonality, we have
\begin{equation}
	\label{eq:critical_low_resolvent}
	\begin{split}
		\norm{f}_2^2
		&=\norm{Pf}_2^2+\norm{(I-P)f}_2^2\\
		&\leq 2K_1\norm{Bf}_2^2
		+(2K_1+1)\norm{(I-P)f}_2^2\\
		&\leq 2K_1\norm{Bf}_2^2
		+(2K_1+1)\norm{(A_s-\lambda)f}_2^2.
	\end{split}
\end{equation}
This gives \eqref{eq:global_resolvent} for $H=A_s$ and
$\lambda<\lambda_0$. Combining this with the high-energy
estimate for $\lambda\geq\lambda_0$ given by
Proposition~\ref{prop:resolvent}, and enlarging the constants
$M$ and $m$ if necessary, we obtain the global resolvent
estimate \eqref{eq:global_resolvent} for every $\lambda\in\R$.
The constants $M$ and $m$ are uniform over all admissible
scale functions and observation sets.
Lemma~\ref{lem:constant_resolvent} then gives observability
for $T>\pi\sqrt M$. Fix $T_0>\pi\sqrt M$.
Applying the observability estimate at time $T_0$ and using
the monotonicity of the observation integral with respect
to $T$, we obtain \eqref{eq:critical_obs} for every
$T\geq T_0$, with a constant independent of $T$.

\medskip\noindent\emph{The supercritical case.}
Assume $\alpha>(2s-1)^{-1}$ and set $H=A_s+1$ and
$a=1/(2s)\in(0,1)$. Since $H\geq1$ is self-adjoint and
$\norm{B}\leq1$, it remains to verify the hypotheses
\eqref{eq:abstract_spectral} and \eqref{eq:abstract_highres}
of Theorem~\ref{thm:abstract}.

For $E\geq1$, let $P_E=\one_{[0,E]}(H)$. Since $H$ is the
Dunkl multiplier with symbol $1+|\xi|^{2s}$, it follows that the transform support of $P_Ef$ lies in $\overline{B(0,E^{a})}$. Applying Proposition~\ref{prop:LS} to $P_Ef$ with $N=E^a$ yields
\begin{equation}
	\norm{P_Ef}_2^2\leq K e^{KE^a}\norm{BP_Ef}_2^2,
	\qquad f\in L_k^2,
\end{equation}
which is precisely \eqref{eq:abstract_spectral}.

Next, set $\lambda_1=\max\{2,\lambda_0+1\}$. For
$\lambda\geq\lambda_1$, we have $\lambda-1\geq\lambda_0$ and
$\lambda-1\geq\lambda/2$. Applying Proposition~\ref{prop:resolvent}
with $\lambda-1$ in place of $\lambda$, and using
$H-\lambda=A_s-(\lambda-1)$, we obtain
\begin{equation}
	\begin{split}
		\norm{f}_2^2
		&\leq C(\lambda-1)^{-\theta}\norm{(H-\lambda)f}_2^2
		+C\norm{Bf}_2^2\\
		&\leq 2^\theta C\lambda^{-\theta}\norm{(H-\lambda)f}_2^2
		+C\norm{Bf}_2^2,
	\end{split}
\end{equation}
for every $f\in\Dom(H)=\Dom(A_s)$. Moreover, the supercritical
assumption implies
\begin{equation}
	0<\theta=2-\frac1s-\frac1{\alpha s}
	=2(1-a)-\frac1{\alpha s}<2(1-a).
\end{equation}
Thus \eqref{eq:abstract_highres} holds, and the parameters satisfy
$0<a<1$ and $0<\theta<2(1-a)$. Theorem~\ref{thm:abstract}
therefore yields
\begin{equation}
	\norm{u_0}_2^2\leq C\exp\bigl(C T^{-2a/\theta}\bigr)
	\int_0^T\norm{Be^{-itH}u_0}_2^2\dd t,
	\qquad T>0.
\end{equation}
Since the spectral and resolvent estimates are uniform over all
admissible scale functions and observation sets, so is the constant $C$.
Finally, we have
\begin{equation}
	\frac{2a}{\theta}
	=\frac{1/s}{2-1/s-1/(\alpha s)}
	=\frac1{2s-1-1/\alpha}=p_{s,\alpha}.
\end{equation}
Since $e^{-itH}=e^{-it}e^{-itA_s}$ and $|e^{-it}|=1$, we have
\begin{equation}
	\norm{Be^{-itH}u_0}_2=\norm{Be^{-itA_s}u_0}_2
	=\norm{e^{-itA_s}u_0}_{L_k^2(\OO)}.
\end{equation}
Substituting these identities into the preceding observability
estimate gives \eqref{eq:main_obs}.

For completeness, the observability estimates in both cases extend
from $\Dom(A_s)$ to all of $L_k^2$. Indeed, for $u_0\in L_k^2$, set
$u_{0,n}=\one_{[0,n]}(A_s)u_0$. By the spectral theorem,
$u_{0,n}\in\Dom(A_s)$ and $u_{0,n}\to u_0$ in $L_k^2$.
By unitarity of $e^{-itA_s}$ and $\norm{B}\leq1$, for every fixed $T>0$, we have
\begin{equation}
	\begin{aligned}
		\int_0^T\norm{Be^{-itA_s}(u_{0,n}-u_0)}_2^2\dd t
		&\leq\int_0^T\norm{e^{-itA_s}(u_{0,n}-u_0)}_2^2\dd t\\
		&=T\norm{u_{0,n}-u_0}_2^2\longrightarrow0.
	\end{aligned}
\end{equation}
Hence $Be^{-itA_s}u_{0,n}\to Be^{-itA_s}u_0$ in
$L^2((0,T);L_k^2)$. Passing to the limit in the observability
estimates for $u_{0,n}$ proves the asserted estimates for every $u_0\in L_k^2$.
\end{proof}

\begin{proof}[Proof of Corollary~\ref{cor:standard}]
	Taking $s=1$ in Theorem~\ref{thm:main}, we see that the critical value of
	$\alpha$ is $1$. Thus, observability holds for all sufficiently
	large times when $\alpha=1$, and for every $T>0$ when $\alpha>1$.
	In the latter case, the observability cost satisfies
	\begin{equation}
		C_{\mathrm{obs}}(T)
		\leq C\exp\left(CT^{-\frac{\alpha}{\alpha-1}}\right),
	\end{equation}
	since
	\begin{equation}
		p_{1,\alpha}=\left(1-\frac{1}{\alpha}\right)^{-1}
		=\frac{\alpha}{\alpha-1}.
	\end{equation}
	If $\alpha\geq2$, then $p_{1,\alpha}\leq2$. Hence, for
	$0<T\leq1$, we have $T^{-p_{1,\alpha}}\leq T^{-2}$,
	and therefore
	\begin{equation}
		C_{\mathrm{obs}}(T)\leq C\exp\left(\frac{C}{T^2}\right).
	\end{equation}
	For $T\geq1$, applying the observability estimate at time $1$
	and using the nonnegativity of the observation integrand,
	we obtain
	\begin{equation}
		\begin{split}
			\norm{u_0}_{L_k^2}^2
			&\leq Ce^C\int_0^1
			\norm{e^{-itA_1}u_0}_{L_k^2(\OO)}^2\dd t\\
			&\leq Ce^C\int_0^T
			\norm{e^{-itA_1}u_0}_{L_k^2(\OO)}^2\dd t.
		\end{split}
	\end{equation}
	Setting $C'=Ce^C$ (with $C\geq1$), we have, for $T\geq1$,
	\begin{equation}
		C_{\mathrm{obs}}(T)\leq C'
		\leq C'\exp\left(\frac{C'}{T^2}\right).
	\end{equation}
	Since $C'\geq C$, combining this with the estimate for
	$0<T\leq1$ yields
	\begin{equation}
		C_{\mathrm{obs}}(T)
		\leq C'\exp\left(\frac{C'}{T^2}\right),
		\qquad T>0.
	\end{equation}
	This completes the proof.
\end{proof}

\subsection{Exact controllability}\label{sec:control}

We now give the dual control consequence of the time interval observability theorem. Let $J_\OO:L_k^2(\OO)\to L_k^2$ denote extension by zero.

\begin{corollary}\label{cor:control}
Under the hypotheses of Theorem~\ref{thm:main}, let $T\geq T_0$ in the critical case, and let $T>0$ in the supercritical case. For every $u_0,u_1\in L_k^2$, there is
$g\in L^2((0,T);L_k^2(\OO))$ such that the mild solution of
\begin{equation}\label{eq:controlled}
 i\partial_tu-A_su=J_\OO g,\qquad u(0)=u_0,
\end{equation}
satisfies $u(T)=u_1$. In the supercritical case the control can be chosen such that
\begin{equation}\label{eq:controlcost}
 \norm g_{L^2((0,T);L_k^2(\OO))}
 \leq C\exp(C T^{-p_{s,\alpha}})
 \norm{u_1-e^{-iTA_s}u_0}_2.
\end{equation}
In the critical case the prefactor is uniform for $T\geq T_0$.
\end{corollary}
\begin{proof}
Let $U(t)=e^{-itA_s}$ and set $X_T=L^2((0,T);L_k^2(\OO))$.
Define the reachability operator $\mathcal W_T:X_T\to L_k^2$ by
\begin{equation}
	\mathcal W_Tg=\int_0^T U(T-t)J_\OO g(t)\dd t.
\end{equation}
Since $U(t)$ is unitary and $J_\OO$ is an isometry, $\mathcal W_T$ is bounded.
Its adjoint is given by
\begin{equation}
	(\mathcal W_T^*f)(t)=J_\OO^*U(t-T)f,
\end{equation}
where $J_\OO^*$ is the restriction operator to $\OO$.

Given $f\in L_k^2$, set $h=U(-T)f$. Then $f=U(T)h$,
$\norm{h}_2=\norm{f}_2$, and $U(t-T)f=U(t)h$.
By the observability estimate of Theorem~\ref{thm:main},
\begin{equation}
	\begin{split}
		\norm{\mathcal W_T^*f}_{X_T}^2
		&=\int_0^T
		\norm{J_\OO^*U(t)h}_{L_k^2(\OO)}^2\dd t\\
		&\geq C_{\mathrm{obs}}(T)^{-1}\norm{h}_2^2
		=C_{\mathrm{obs}}(T)^{-1}\norm{f}_2^2.
	\end{split}
\end{equation}
Consequently, the bounded self-adjoint operator
$G_T=\mathcal W_T\mathcal W_T^*$ satisfies
\begin{equation}
	\ip{G_Tf}{f}_{L_k^2}
	=\norm{\mathcal W_T^*f}_{X_T}^2
	\geq C_{\mathrm{obs}}(T)^{-1}\norm{f}_2^2.
\end{equation}
Thus $G_T\geq C_{\mathrm{obs}}(T)^{-1}I$, and the spectral theorem implies that $G_T$ is invertible on $L_k^2$ with
\begin{equation}
	\norm{G_T^{-1}}_{\mathcal L(L_k^2)}
	\leq C_{\mathrm{obs}}(T).
\end{equation}

For arbitrary $u_0,u_1\in L_k^2$, set
\begin{equation}
	d_T=u_1-U(T)u_0,\qquad
	g=i\mathcal W_T^*G_T^{-1}d_T\in X_T.
\end{equation}
By Duhamel's formula, the corresponding mild solution satisfies
\begin{equation}
	\begin{split}
		u(T)&=U(T)u_0-i\mathcal W_Tg\\
		&=U(T)u_0+G_TG_T^{-1}d_T\\
		&=U(T)u_0+d_T=u_1.
	\end{split}
\end{equation}
Moreover, using $G_T=\mathcal W_T\mathcal W_T^*$, we obtain
\begin{equation}
	\begin{split}
		\norm{g}_{X_T}^2
		&=\norm{\mathcal W_T^*G_T^{-1}d_T}_{X_T}^2\\
		&=\ip{G_TG_T^{-1}d_T}{G_T^{-1}d_T}_{L_k^2}\\
		&=\ip{d_T}{G_T^{-1}d_T}_{L_k^2}\\
		&\leq C_{\mathrm{obs}}(T)\norm{d_T}_2^2.
	\end{split}
\end{equation}
Taking square roots yields
\begin{equation}
	\norm{g}_{X_T}
	\leq C_{\mathrm{obs}}(T)^{1/2}
	\norm{u_1-e^{-iTA_s}u_0}_2.
\end{equation}
The estimates for $C_{\mathrm{obs}}(T)$ in
Theorem~\ref{thm:main} now give \eqref{eq:controlcost},
after renaming the fixed constants. In particular, the control
cost is bounded uniformly for $T\geq T_0$ in the critical case.
\end{proof}

\section{Observation at two times}\label{sec:twotime}

The explicit free propagator gives an exact correspondence between uncertainty and two-time inequalities. With the normalization \eqref{eq:transform}, for $t>0$, we have
\begin{equation}\label{eq:propagator}
 e^{it\Delta_k}v(x)
 =(2t)^{-Q/2}e^{-i\pi Q/4}e^{i|x|^2/(4t)}
 \F\big(e^{i|\cdot|^2/(4t)}v\big)\left(\frac{x}{2t}\right).
\end{equation}
This formula is classical in Dunkl--Schr\"odinger theory; see \cite{Mejjaoli} and \cite[Section~4]{ZXD}. It holds first on a dense smooth class and extends in $L_k^2$ by unitarity. We use the formula only for positive elapsed time, so no choice of a negative-time complex power is involved.

The explicit propagator formula yields the following equivalence between uncertainty and two-time observability inequalities.
\begin{lemma}\label{lem:twotime}
Let $E,F\subset\R^d$ be measurable and let $t>0$. The inequalities
\begin{align}
 \norm f_2^2&\leq C\left(\norm f_{L_k^2(E)}^2+
 \norm{\F f}_{L_k^2(F)}^2\right),\label{eq:twotime_unc}\\
 \norm v_2^2&\leq C\left(\norm v_{L_k^2(E)}^2+
 \norm{e^{it\Delta_k}v}_{L_k^2(2tF)}^2\right)\label{eq:twotime_dynamics}
\end{align}
are equivalent, with the same constant $C$.
\end{lemma}
\begin{proof}
For any $v\in L_k^2$, put $f=e^{i|x|^2/(4t)}v$. Multiplication by this phase preserves all restricted $L_k^2$ norms. Formula~\eqref{eq:propagator} and the change of variables $x=2t\xi$, together with \eqref{eq:homogeneity}, give
\begin{equation}\label{eq:twotime_exact_norm}
	\begin{split}
		\norm{e^{it\Delta_k}v}_{L_k^2(2tF)}^2
		&=(2t)^{-Q}\int_{2tF}
		\left|\F f\left(\frac{x}{2t}\right)\right|^2
		\dd\mu_k(x)\\
		&=(2t)^{-Q}(2t)^Q
		\int_F|\F f(\xi)|^2\dd\mu_k(\xi)\\
		&=\norm{\F f}_{L_k^2(F)}^2.
	\end{split}
\end{equation}

Suppose first that the uncertainty 
inequality~\eqref{eq:twotime_unc} holds. 
Combining it with \eqref{eq:twotime_exact_norm}, we obtain
\begin{equation}
	\begin{split}
		\norm{v}_2^2=\norm{f}_2^2
		&\leq C\left(\norm{f}_{L_k^2(E)}^2
		+\norm{\F f}_{L_k^2(F)}^2\right)\\
		&=C\left(\norm{v}_{L_k^2(E)}^2
		+\norm{e^{it\Delta_k}v}_{L_k^2(2tF)}^2\right),
	\end{split}
\end{equation}
which proves \eqref{eq:twotime_dynamics}.

Conversely, suppose that \eqref{eq:twotime_dynamics} 
holds. Given any $f\in L_k^2$, take
$v(x)=e^{-i|x|^2/(4t)}f(x)$.
Then, using \eqref{eq:twotime_exact_norm} again, we have
\begin{equation}
	\begin{split}
		\norm{f}_2^2=\norm{v}_2^2
		&\leq C\left(\norm{v}_{L_k^2(E)}^2
		+\norm{e^{it\Delta_k}v}_{L_k^2(2tF)}^2\right)\\
		&=C\left(\norm{f}_{L_k^2(E)}^2
		+\norm{\F f}_{L_k^2(F)}^2\right).
	\end{split}
\end{equation}
This proves \eqref{eq:twotime_unc} and hence the 
equivalence of the two inequalities with the same 
constant $C$.
\end{proof}

Combining the uncertainty principle at complementary scales with the preceding lemma, we now prove Theorem~\ref{thm:two_time}.
\begin{proof}[Proof of Theorem~\ref{thm:two_time}]
	Let $b=(2\tau)^{-1}$, $E=\OO_1$ and $F=b\OO_2$.
	Set $\widetilde\rho_2(x)=b\rho_2(x/b)$.
	Since $B(x,\widetilde\rho_2(x))=bB(x/b,\rho_2(x/b))$,
	the homogeneity of $\mu_k$ and the thickness of $\OO_2$ give
	\begin{equation}
		\begin{split}
			\frac{\mu_k(F\cap B(x,\widetilde\rho_2(x)))}
			{\mu_k(B(x,\widetilde\rho_2(x)))}
			&=\frac{b^Q\mu_k(\OO_2\cap B(x/b,\rho_2(x/b)))}
			{b^Q\mu_k(B(x/b,\rho_2(x/b)))}\\
			&\geq\gamma_\tau.
		\end{split}
	\end{equation}
	Thus $F$ is $(\gamma_\tau,\widetilde\rho_2;\mu_k)$-thick.
	Moreover, since $r_{1/p}(x)=\max\{1,|x|\}^{-1/p}$ and
	$\max\{1,|x|/b\}\geq\max\{1,|x|\}/\max\{1,b\}$, we have
	\begin{equation}
		\begin{split}
			\widetilde\rho_2(x)
			&\leq A_2b\,r_{1/p}(x/b)\\
			&\leq A_2b\max\{1,b\}^{1/p}r_{1/p}(x)
			=:A_{2,\tau}r_{1/p}(x).
		\end{split}
	\end{equation}
	
	By the definition of thickness, $E^c$ and $F^c$ are thin with
	parameter $1-\gamma_\tau$ at scales $\rho_1$ and
	$\widetilde\rho_2$, respectively. Since $\rho_1\leq A_1r_p$
	and $\widetilde\rho_2\leq A_{2,\tau}r_{1/p}$,
	Lemma~\ref{lem:scale} gives
	\begin{equation}
		\begin{split}
			\mu_k(E^c\cap B(x,r_p(x)))
			&\leq C_1(1-\gamma_\tau)\mu_k(B(x,r_p(x))),\\
			\mu_k(F^c\cap B(x,r_{1/p}(x)))
			&\leq C_2(1-\gamma_\tau)\mu_k(B(x,r_{1/p}(x))),
		\end{split}
	\end{equation}
	where $C_1,C_2$ depend only on the fixed parameters and the root data.
	Let $\varepsilon_p>0$ be the threshold in
	Theorem~\ref{thm:uncertainty} and set $K_\tau=\max\{1,C_1,C_2\}$.
	Choose $\gamma_\tau\in(0,1)$ so that
	\begin{equation}
		K_\tau(1-\gamma_\tau)\leq\varepsilon_p.
	\end{equation}
	Applying Theorem~\ref{thm:uncertainty} to the thin sets
	$E^c$ and $F^c$, we obtain \eqref{eq:twotime_unc} for this pair, i.e.,
	\begin{equation}
		\norm{f}_2^2\leq C_p\left(
		\norm{f}_{L_k^2(E)}^2+\norm{\F f}_{L_k^2(F)}^2\right),
		\qquad f\in L_k^2.
	\end{equation}
	Since $2\tau F=\OO_2$, Lemma~\ref{lem:twotime} with $t=\tau$
	yields, with $C_\tau=C_p$,
	\begin{equation}
		\norm{v}_2^2\leq C_\tau\left(
		\norm{v}_{L_k^2(\OO_1)}^2+
		\norm{e^{i\tau\Delta_k}v}_{L_k^2(\OO_2)}^2\right),
		\qquad v\in L_k^2.
	\end{equation}
	Finally, for any $S\in\mathbb R$ and $u_0\in L_k^2$, take
	$v=e^{iS\Delta_k}u_0$. By unitarity and the group property,
	\begin{equation}
		\norm{v}_2=\norm{u_0}_2,\qquad
		e^{i\tau\Delta_k}v=e^{i(S+\tau)\Delta_k}u_0.
	\end{equation}
	Substituting these identities into the preceding observability
	inequality gives \eqref{eq:two_time}. The constants are independent
	of $S$, $u_0$, the observation sets and their scale functions,
	as required.
\end{proof}

\begin{remark}
The density threshold in Theorem~\ref{thm:two_time} is allowed to depend on the fixed time gap $\tau$. Thus that theorem alone does not give Theorem~\ref{thm:main}(ii), which fixes the observation class before the time is chosen. It does give a useful integrated consequence: with $p=1$ and $\OO_1=\OO_2=\OO$, integration of \eqref{eq:two_time} over $S\in(0,\tau)$ gives
\[
 \norm{u_0}_2^2\leq\frac{C_\tau}{\tau}
 \int_0^{2\tau}\norm{e^{it\Delta_k}u_0}_{L_k^2(\OO)}^2\dd t.
\]
The same fixed density threshold is used throughout this integration.
\end{remark}

\end{document}